\documentclass[10pt]{amsart}

\usepackage{amsmath,amssymb,latexsym,cite,mathrsfs}
\usepackage[normalem]{ulem}
\usepackage{mathtools}
\usepackage[utf8]{inputenc}
\usepackage{color,enumitem,graphicx}
\usepackage[hidelinks,linktocpage,pdfpagelabels,
bookmarksnumbered,bookmarksopen]{hyperref}
\usepackage[english]{babel}

\usepackage[left=2.9cm,right=2.9cm,top=2.8cm,bottom=2.8cm]{geometry}
\usepackage[hyperpageref]{backref}

\makeatletter
\providecommand\@dotsep{5}
\def\listtodoname{List of Todos}
\def\listoftodos{\@starttoc{tdo}\listtodoname}
\makeatother

\numberwithin{equation}{section}

\newtheorem{theorem}{Theorem}[section]

\newtheorem{lemma}[theorem]{Lemma}
\newtheorem{corollary}[theorem]{Corollary}

\newtheorem{remark}{Remark}

\newenvironment{dem}[1][Proof]{\noindent\textbf{#1.} }{\hfill \rule{0.5em}{0.5em}}
\everymath{\displaystyle}

\newcommand{\R}{\mathbb{R}}

\begin{document}

\title{A Benci-Cerami type problem for the Finsler p-Laplacian}
\author{Alânnio B. Nóbrega}
\address[Alânnio B. Nóbrega]
{\newline\indent Unidade Acadêmica de Matemática
\newline\indent 
Universidade Federal de Campina Grande 
\newline\indent
58429-970, Campina Grande - PB, Brazil} 
\email{alannio@mat.ufcg.edu.br}

\author{Josyclesio L. Silva}
\address[Josyclesio L. Silva]
{\newline\indent Departamento de Matemática e Estatistica
\newline\indent
Universidade do Estado do Rio Grande do Norte
\newline\indent
59625-620, Mossoró - RN, Brazil}
\email{josyclesiosilva@uern.br}

\pretolerance10000

\begin{abstract}
We prove the existence of a finite-energy solution, positive almost everywhere, to the critical equation
\[
-\Delta_p^H u+a(x)|u|^{p-2}u=|u|^{p^*-2}u
\quad\text{in }\mathbb R^N,
\]
{where $1<p<N$, $p^*=Np/(N-p)$, and the anisotropy $H$ is positively homogeneous and uniformly convex, but not necessarily even. The potential $a\ge0$, $a\not\equiv0$, is only assumed to belong to $L^{N/p}(\mathbb R^N)$, with $\|a\|_{L^{N/p}}<S_H(2^{p/N}-1)$, where $S_H$ is the sharp anisotropic Sobolev constant. }
{The proof relies on an energy decomposition for Palais--Smale sequences of the functional with potential and on a barycenter defined through the polar of $\xi\mapsto H(-\xi)$; the minimax argument is carried out in the cone of nonnegative functions.}
\end{abstract}

\thanks{A. Nóbrega was partially supported by CNPq/Brazil 308.910/2026-5.} 

\maketitle

\section{Introduction}
{We study positive solutions of the critical anisotropic problem}
\begin{equation*}
\left\{
\begin{aligned}
-\Delta_p^H u+a(x)|u|^{p-2}u&=|u|^{p^*-2}u &&\text{in }\mathbb R^N,\\
u&\in D^{1,p}(\mathbb R^N),\qquad u>0,
\end{aligned}
\right.
\leqno{(P)}
\end{equation*}
where {$1<p<N$}, $p^*=Np/(N-p)$ and $a$ is a nonnegative potential. The Finsler $p$-Laplacian is defined by
\[
\Delta_p^H u=\operatorname{div}\bigl(H^{p-1}(\nabla u)\nabla H(\nabla u)\bigr).
\]
{Here $H:\mathbb R^N\to[0,\infty)$ is a Minkowski function: it is convex, positive away from the origin, positively homogeneous of degree one, of class $C^2$ away from the origin, and its unit ball is uniformly convex in the sense of $(H_3)$ below. The Euclidean case $H(\cdot)=|\cdot|$ is included, but $H$ need not be even, that is, we allow $H(\xi)\ne H(-\xi)$.}

{The main obstruction is the lack of compactness of the critical Sobolev embedding on $\mathbb R^N$: translations and critical dilations produce sequences of bounded energy whose mass escapes to infinity or concentrates at a point, and a nonnegative potential rules out neither mechanism. In fact, under} the hypotheses of our main result, the infimum of
\[
\int_{\mathbb R^N}\bigl(H^p(\nabla u)+a(x)|u|^p\bigr)\,dx,
\qquad \|u\|_{p^*}=1,
\]
equals the sharp anisotropic Sobolev constant and is not attained.
{Indeed, the infimum is at least $S_H$ because $a\ge0$, and it equals $S_H$ because the quotient tends to $S_H$ along concentrating anisotropic bubbles (Lemma~\ref{lema9}). If it were attained at some $u$, then $u$ would be an extremal of the sharp anisotropic Sobolev inequality with $\int_{\mathbb R^N}a(x)|u|^p\,dx=0$. By the Euler--Lagrange equation and $\|u\|_{p^*}=1$, the function $S_H^{(N-p)/p^2}u$ solves the limiting equation with energy $S_H^{N/p}/N$. Lemma~\ref{lema:energy}\,(ii) excludes a change of sign, and its proof gives $|u|>0$ almost everywhere. This contradicts the positivity of $a$ on a set of positive measure.} We therefore seek a critical point at a higher energy level where concentration can be excluded.

{Anisotropic energies go back to the theory of crystal shapes. Wulff \cite{Wulff} described the equilibrium shape of a crystal with orientation-dependent surface tension, and Taylor \cite{Taylor1978} treated the corresponding fixed-volume problem by geometric measure theory. Fonseca revisited the Wulff theorem in \cite{Fonseca1991}, and Fonseca and M\"uller \cite{FonsecaMuller1991} gave a uniqueness proof based on a sharpened Brunn--Minkowski inequality. For Minkowski and Finsler geometry we refer to \cite{Antonelli,Bao,Shen}.}

{In the Euclidean semilinear case $H(\cdot)=|\cdot|$, $p=2$, two classical mechanisms produce solutions of the critical Dirichlet problem in bounded domains: lower-order perturbations and the topology of the domain.} Brezis and Nirenberg \cite{BrezisNirenberg1983} showed that a linear perturbation can produce positive solutions even on star-shaped domains, under suitable dimensional and spectral conditions. For the unperturbed critical equation, Coron \cite{Coron} obtained positive solutions on domains with a sufficiently small hole, while Bahri and Coron \cite{BahriCoron1988} established existence under a nontrivial homology assumption{; see also the survey \cite{Brezis}}. {Quasilinear versions were studied by} Guedda and V\'eron \cite{Gueda} and Garc\'ia Azorero and Peral Alonso \cite{Garcia}. Related critical problems are treated in \cite{Ben,Passaseo,Wang}.

{Our starting point is the whole-space problem of Benci and Cerami \cite{Benci},}
\begin{equation}
-\Delta u+a(x)u=|u|^{2^*-2}u\quad\text{in }\mathbb R^N,
\qquad 2^*=\frac{2N}{N-2}.
\label{eq:base}
\end{equation}
{They obtained a positive finite-energy solution when $a\ge0$ is bounded away from zero near some point, is integrable with exponents in an interval containing $N/2$, and satisfies}
\[
\|a\|_{L^{N/2}(\mathbb R^N)}<S(2^{2/N}-1).
\]
{Here $S$ is the best constant in the Euclidean Sobolev inequality. The proof combines Struwe's global compactness theorem \cite{Struwe} with a barycenter map and a minimax argument based on a deformation that preserves nonnegativity.}

{Alves \cite{Alves} extended this approach to the quasilinear equation}
\begin{equation}
-\Delta_pu+a(x)|u|^{p-2}u=|u|^{p^*-2}u
\quad\text{in }\mathbb R^N,
\label{eq:plaplacian}
\end{equation}
{with $2\le p<N$. Using Lions' concentration--compactness principle \cite{Lions}, he proved a global compactness result and found a positive solution with energy between $S^{N/p}/N$ and $2S^{N/p}/N$, assuming integrability of $a$ around $N/p$ and $\|a\|_{N/p}<S(2^{p/N}-1)$; here $S$ is the best Sobolev constant in $D^{1,p}(\mathbb R^N)$.}
{Mercuri and Willem \cite[Theorem 5.2]{MercuriWillem} proved a global compactness result for Palais--Smale sequences of the Euclidean functional with $a\in L^{N/p}(\mathbb R^N)$ and $1<p<N$. Theorem~\ref{teo1} establishes the corresponding energy decomposition for the Finsler $p$-Laplacian with possibly non-even $H$.}

{The method has been adapted to other operators.} Alves and do \'O \cite{AlvesDoO2002} treated a fourth-order critical equation driven by the biharmonic operator. Correia and Figueiredo \cite{Correia} considered the fractional equation
\[
(-\Delta)^su+a(x)u=|u|^{2_s^*-2}u
\quad\text{in }\mathbb R^N,
\qquad 2_s^*=\frac{2N}{N-2s},\quad 0<s<1,\ N>2s,
\]
and proved a fractional version of Struwe's global compactness theorem. {Correia and Oliveira \cite{CorreiaOliveira2022} later extended these arguments to critical fractional systems.}

{In the anisotropic setting, a key ingredient is the classification of positive finite-energy solutions of the limiting equation}
\begin{equation}
-\Delta_p^H u=u^{p^*-1}\quad\text{in }\mathbb R^N,
\qquad u>0,\quad u\in D^{1,p}(\mathbb R^N).
\label{prob.critico}
\end{equation}
{Ciraolo, Figalli and Roncoroni \cite{Ciraolo-Figalli} classified these solutions in convex cones, the whole space included, and proved sharp anisotropic Sobolev inequalities. In $\mathbb R^N$ the solutions are the anisotropic Talenti bubbles, obtained from a single profile by translations and dilations; their formula, which involves the reflected polar when $H$ is not even, is recalled in Section 4. They are the extremals of}
\begin{equation}
\|u\|_{L^{p^*}(\mathbb R^N)}
\le S_H^{-1/p}\|H(\nabla u)\|_{L^p(\mathbb R^N)},
\label{desig.sob}
\end{equation}
where
\[
S_H=\inf_{u\in D^{1,p}(\mathbb R^N)\setminus\{0\}}
\frac{\displaystyle\int_{\mathbb R^N}H^p(\nabla u)\,dx}
{\displaystyle\left(\int_{\mathbb R^N}|u|^{p^*}\,dx\right)^{p/p^*}}.
\]
{More recently, Antonini, Ciraolo and Gatti \cite{Ciraolo} obtained a Struwe-type decomposition of Palais--Smale sequences for the anisotropic limiting functional, together with interaction estimates between bubbles and quantitative stability.} Other anisotropic critical boundary-value problems include the Brezis--Nirenberg type results of Biagi, Esposito, Roncoroni and Vecchi \cite{Biagi}, and the critical Neumann problem studied by Madeira, Miyagaki and N\'obrega \cite{Alannio}.
{Both \cite{Ciraolo-Figalli} and \cite{Biagi} allow non-symmetric $H$ and already use the reflected polar; \cite{Biagi} deals with bounded domains. }{To the best of our knowledge, the existence problem in $\mathbb R^N$ with a nonnegative potential in $L^{N/p}(\mathbb R^N)$ has not been treated for the Finsler $p$-Laplacian.}

{We prove a Benci--Cerami type existence result for the anisotropic equation with a nonnegative potential $a\in L^{N/p}(\mathbb R^N)$, for every $1<p<N$ and without assuming that $H$ is even.

The proof follows the scheme of \cite{Benci,Alves}. The compactness required at the minimax level comes from an energy decomposition for arbitrary Palais--Smale sequences of the functional with potential (Theorem~\ref{teo1}), which separates the energy carried by one-sign and by nodal profiles. Reflection preserves the sharp Sobolev constant, $S_{\widehat H}=S_H$ for $\widehat H(\xi):=H(-\xi)$, and hence both energy thresholds; the lack of evenness enters through the barycenter and the sign. The barycenter is defined with the weight $\nabla\hat H_0$ and vanishes on the anisotropic bubbles centered at the origin; here $\hat H_0(x)=H_0(-x)$ is the reflected polar, that is, the polar of $\widehat H$ (Section 2). As in \cite[Proposition 4.8]{MercuriMolle}, a critical point of $\mathcal I$ below $\frac2NS_H^{N/p}$ does not change sign, but when $H$ is not even a nonpositive solution $u$ does not give a positive one, since $-u$ solves the equation for $\widehat H$. We therefore carry out the minimax argument in the cone of nonnegative functions, with the explicit deformation of Lemma~\ref{lem:positive-deformation}; see Remark~\ref{rem:sign} for the alternative by truncation.}

Our main existence result is the following.
\begin{theorem}
\label{thm:main-existence}
Let {$1<p<N$}, and let $H$ satisfy $(H_1)$--$(H_3)$ below.
{Assume that $a\in L^{N/p}(\mathbb R^N)$ is nonnegative and satisfies
\begin{itemize}
\item[$(a_1)$] $|\{x\in\mathbb R^N:a(x)>0\}|>0$;
\item[$(a_2)$] $\|a\|_{L^{N/p}(\mathbb R^N)}<S_H(2^{p/N}-1)$.
\end{itemize}
Then $(P)$ admits a weak solution $u\in D^{1,p}(\mathbb R^N)$, with $u>0$ almost everywhere in $\mathbb R^N$, such that}
\[
\frac1N S_H^{N/p}<\mathcal I(u)<\frac2N S_H^{N/p},
\]
where
\[
\mathcal I(u)=\frac1p\int_{\mathbb R^N}
\bigl(H^p(\nabla u)+a(x)|u|^p\bigr)\,dx
-\frac1{p^*}\int_{\mathbb R^N}|u|^{p^*}\,dx.
\]
\end{theorem}

{For $H(\xi)=|\xi|$, Theorem~\ref{thm:main-existence} keeps the threshold of \cite{Benci,Alves} without requiring $a\in L^s(\mathbb R^N)$ for $s$ near $N/p$. In the Euclidean case, Mercuri and Molle \cite{MercuriMolle} obtained a nontrivial nonnegative solution for $1<p<N$, assuming only that $a\in L^{N/p}(\mathbb R^N)$ has small norm. Our contribution is the anisotropic, possibly non-even case. Without additional local integrability of $a$ we only obtain positivity almost everywhere. Remark~\ref{rem:weaker-smallness} gives a strictly weaker condition on the potential and shows that the result also covers some potentials with norm above the stated threshold.}

{In the minimax argument, the barycenter constraint places the minimax level strictly above the ground-state level, and the smallness of $a$ keeps it below the level at which two profiles can appear; compactness at this level gives the solution.

Section 2 collects the assumptions on $H$ and the properties of the operator. Section 3 contains the splitting lemmas and the global compactness theorem, and Section 4 the minimax argument and the proof of Theorem~\ref{thm:main-existence}.}

{\subsection{Methodology}\label{sec:methodology}
During the preparation of this work, the authors used ChatGPT (OpenAI, GPT-6.2 Sol) and Claude (Anthropic, Claude Opus 5.5) to improve the presentation, to check arguments, and to contribute to some extensions of the results and parts of the proofs. The overall strategy and the original version of the results are due to the authors, who verified all AI-assisted material and take full responsibility for the content.}

\par

\section{{The anisotropic \texorpdfstring{$p$}{p}-Laplacian: assumptions and basic properties}}
{Throughout the paper $1<p<N$, and $D^{1,p}(\mathbb R^N)$ carries its usual norm $\|\nabla u\|_p$; the possibly non-symmetric quantity $\|H(\nabla u)\|_p$ enters only through the functional. We assume that} $H:\mathbb R^N\to[0,\infty)$ is convex, belongs to $C^2(\mathbb R^N\setminus\{0\})$ and satisfies
\begin{itemize}
\item[$(H_1)$] {$H(t\xi)=tH(\xi)$ for every $t>0$ and $\xi\in\mathbb R^N$;}
\item[$(H_2)$] {$H(\xi)>0$ for every $\xi\ne0$;}
\item[$(H_3)$] the principal curvatures of the level surface $\{H=1\}$ are bounded below by a positive constant.
\end{itemize}
{Thus $(H_3)$ is a differential uniform convexity assumption on the unit ball. Together with homogeneity and regularity, it implies that} there exist $0<\lambda\le\Lambda$ such that
\[
\lambda|\eta|^2\le
\left\langle\frac12D^2(H^2)(\xi)\eta,\eta\right\rangle
\le\Lambda|\eta|^2
\qquad(\xi\ne0,\ \eta\in\mathbb R^N).
\]
Here
\[
\frac12D^2(H^2)=H D^2H+\nabla H\otimes\nabla H.
\]
{We call such an $H$ a Minkowski function. Evenness is not assumed; if $H(\xi)=H(-\xi)$, the structure is called reversible, and then $H(t\xi)=|t|H(\xi)$ for all real $t$.}

{A typical non-reversible example is the Randers function}
{\[
H(\xi)=\sqrt{\langle A\xi,\xi\rangle}+\langle b,\xi\rangle,
\qquad \langle A^{-1}b,b\rangle<1,
\]}
{where $A$ is symmetric and positive definite. The condition on $b$ guarantees $(H_1)$--$(H_3)$, and $H$ is not even when $b\ne0$. Randers structures arise in Zermelo's navigation problem, where a drift distinguishes opposite directions \cite{Zermelo}; see also \cite{Antonelli,Bao,Shen}.}

\medskip
\noindent\textbf{Euclidean bounds and the gradient operator.}
{By continuity and $(H_2)$, $H$ has a positive minimum and a finite maximum on the Euclidean unit sphere; hence, by $(H_1)$, there exist $0<C_1\le C_2<\infty$ such that}
{\begin{equation}
C_1|\xi|\le H(\xi)\le C_2|\xi|
\qquad\text{for every }\xi\in\mathbb R^N.
\label{desig}
\end{equation}}
In particular, we set $H(0)=0$.

{For every $p>1$, $H^p$ is strictly convex, and there exist} $\gamma,\Gamma>0$ such that
\begin{align*}
\langle D^2(H^p)(\xi)\zeta,\zeta\rangle
&\ge\gamma|\xi|^{p-2}|\zeta|^2,\\
\sum_{i,j=1}^N|\partial_{ij}(H^p)(\xi)|
&\le\Gamma|\xi|^{p-2}
\qquad(\xi\ne0,\ \zeta\in\mathbb R^N).
\end{align*}
These estimates follow from
\[
\frac1pD^2(H^p)
=H^{p-2}\bigl(H D^2H+(p-1)\nabla H\otimes\nabla H\bigr)
\]
and the preceding ellipticity and Euclidean bounds; see also \cite{Cozzi}.

The gradient of $H^p/p$ has the continuous extension
{\[
\nabla(H^p/p)(\xi)=
\begin{cases}
H^{p-1}(\xi)\nabla H(\xi),&\xi\ne0,\\
0,&\xi=0.
\end{cases}
\]}
For $p\ge2$ this map is locally Lipschitz on $\mathbb R^N$ and $C^1$ away from the origin. For $p>2$, it is also $C^1$ at the origin, with derivative zero. {For $p=2$, differentiability at the origin is not needed.}
{For $1<p<2$ it is $C^1$ away from the origin and H\"older continuous on $\mathbb R^N$; see \eqref{eq:A-increment} below.}

The Hessian estimates and positive homogeneity yield the growth, coercivity and uniform monotonicity bounds
\begin{align*}
|\nabla(H^p/p)(\xi)|&\le C|\xi|^{p-1},\\
\nabla(H^p/p)(\xi)\cdot\xi&=H^p(\xi)\ge C_1^p|\xi|^p,\\
\bigl(\nabla(H^p/p)(\xi)-\nabla(H^p/p)(\eta)\bigr)\cdot(\xi-\eta)
&\ge c|\xi-\eta|^p
\qquad(\xi,\eta\in\mathbb R^N){,\ \text{if }p\ge2}.
\end{align*}
{The last estimate follows by integrating $D^2(H^p/p)$ along the segment from $\eta$ to $\xi$. The same argument gives, for $1<p<2$,
\begin{equation}
\bigl(\nabla(H^p/p)(\xi)-\nabla(H^p/p)(\eta)\bigr)\cdot(\xi-\eta)
\ge c(|\xi|+|\eta|)^{p-2}|\xi-\eta|^2
\qquad(|\xi|+|\eta|>0),
\label{eq:monot-p-small}
\end{equation}
and, for every $p>1$,
\begin{equation}
|\nabla(H^p/p)(\xi)-\nabla(H^p/p)(\eta)|\le
\begin{cases}
C(|\xi|+|\eta|)^{p-2}|\xi-\eta|,&p\ge2,\\
C|\xi-\eta|^{p-1},&1<p<2.
\end{cases}
\label{eq:A-increment}
\end{equation}}
{For $1<p<2$ and $\xi\ne\eta$, projecting onto the line spanned by $\xi-\eta$ gives}
\[
\int_0^1|\eta+t(\xi-\eta)|^{p-2}\,dt
\le |\xi-\eta|^{p-2}\sup_{s\in\mathbb R}\int_0^1|t-s|^{p-2}\,dt
=\frac{2^{2-p}}{p-1}|\xi-\eta|^{p-2}.
\]
{since the projected length is at most the original length, $p-2<0$ and the supremum is attained at $s=1/2$; hence the Hessian bound is integrable along the segment.}
 If the segment meets the origin, we integrate on either side and pass to the limit by continuity of $\nabla(H^p/p)$ at zero. This proves the singular case of \eqref{eq:A-increment}.

\medskip
\noindent\textbf{The polar and its reflection.}
The polar of $H$ is
{\[
H_0(x)=\sup_{H(\xi)\le1}\langle x,\xi\rangle
=\sup_{\xi\ne0}\frac{\langle x,\xi\rangle}{H(\xi)}.
\]}
It is convex, positive away from zero, positively homogeneous and of class $C^2(\mathbb R^N\setminus\{0\})$.
{For $y\in\mathbb R^N$ and $r>0$ we write $B_r^{H_0}(y)=\{x\in\mathbb R^N:H_0(x-y)<r\}$ for the Wulff ball. When $H$ is not even, this set is not symmetric with respect to $y$, and the same convention is used in every change of variables below.} Duality also gives
{\[
H(x)=\sup_{\xi\ne0}\frac{\langle x,\xi\rangle}{H_0(\xi)}.
\]}
{We shall use the following facts; see \cite{Cozzi,Zhou}.}
{\begin{lemma}
For every $x,y\in\mathbb R^N$,
\[
H(x+y)\le H(x)+H(y),
\qquad
|H(x)-H(y)|\le\max\{H(x-y),H(y-x)\}\le C_2|x-y|.
\]
For every $x\ne0$, there is a constant $C>0$, independent of $x$, such that
\[
C^{-1}\le|\nabla H(x)|\le C,
\qquad C^{-1}\le|\nabla H_0(x)|\le C.
\]
Moreover,
\begin{align*}
\langle x,\nabla H(x)\rangle&=H(x),
&\langle x,\nabla H_0(x)\rangle&=H_0(x),\\
H(\nabla H_0(x))&=1,
&H_0(\nabla H(x))&=1.
\end{align*}
\end{lemma}}

{The inequalities follow from convexity and homogeneity, and the identities are Euler's identity and polar duality. The gradient bounds follow from homogeneity of degree zero and continuity on the unit sphere (upper bounds), and from Euler's identity and the Euclidean lower bounds for $H$ and $H_0$ (lower bounds).}

{Finally, the reflected polar is}
\[
\hat H_0(x)=H_0(-x).
\]
For $x\ne0$, the chain rule and polar duality give
\[
\nabla\hat H_0(x)=-\nabla H_0(-x),
\qquad H(-\nabla\hat H_0(x))=1,
\qquad \langle x,\nabla\hat H_0(x)\rangle=\hat H_0(x).
\]
{If $H$ is not even, then in general $H(\nabla\hat H_0(x))\neq1$.}

\par

\section{{Global compactness and the Palais--Smale condition}}

{In this section we prove a global compactness theorem for Palais--Smale sequences of $(P)$ and determine the energy range where compactness holds. Throughout, $a\ge0$ and $a\in L^{N/p}(\mathbb R^N)$. The energy functional $\mathcal I:D^{1,p}(\mathbb R^N)\to\mathbb R$ is}
\begin{equation*}
\mathcal I(u)=\frac1p\int_{\mathbb R^{{N}}}H^p(\nabla u)\,dx
+\frac1p\int_{\mathbb R^{{N}}}a(x)|u|^p\,dx
-\frac1{p^*}\int_{\mathbb R^{{N}}}|u|^{p^*}\,dx.
\end{equation*}

{By the assumptions on $H$ and $a$ and the Sobolev embedding, $\mathcal I\in C^1(D^{1,p}(\mathbb R^N),\mathbb R)$ and}
\[
\mathcal I'(u)(v)=\int_{\mathbb R^N}H^{p-1}(\nabla u)
\langle\nabla H(\nabla u),\nabla v\rangle\,dx
+\int_{\mathbb R^N}a(x)|u|^{p-2}uv\,dx
-\int_{\mathbb R^N}|u|^{p^*-2}uv\,dx.
\]
{Thus, the critical points of $\mathcal I$ are precisely the weak solutions of the equation in $(P)$.

We say that $(u_n)\subset D^{1,p}(\mathbb R^N)$ is a Palais--Smale sequence at level $c$, or a $(PS)_c$ sequence, if
\[
\mathcal I(u_n)\longrightarrow c,
\qquad
\|\mathcal I'(u_n)\|_{(D^{1,p}(\mathbb R^N))'}\longrightarrow0.
\]

{The first lemma allows us to pass to the limit in the principal part of the equation.}}
\begin{lemma}
    If $u_n \rightharpoonup u$ in $D^{1,p}(\mathbb{R}^N)$ and $(u_n)$ is a $(PS)_c$ sequence for $\mathcal{I}$, then for every $\varphi \in D^{1,p}(\mathbb{R}^N)$, one has
    \[
    \int_{\mathbb{R}^N} H^{p-1}(\nabla u_n)\, \langle \nabla H(\nabla u_n), \nabla \varphi \rangle \, dx
    \to
    \int_{\mathbb{R}^N} H^{p-1}(\nabla u)\, \langle \nabla H(\nabla u), \nabla \varphi \rangle \, dx.
    \]
    \label{lema2}
\end{lemma}
\medskip
\begin{dem}
    Set $A(\xi)=H^{p-1}(\xi)\nabla H(\xi)$ for $\xi\ne0$,
    with $A(0)=0$. The assumptions on $H$ imply that $A$ is
    continuous and strictly monotone, and that
    \[
    A(\xi)\cdot\xi=H^p(\xi)\ge c|\xi|^p,
    \qquad |A(\xi)|\le C|\xi|^{p-1}.
    \]
    Since $u_n\rightharpoonup u$ in $D^{1,p}(\mathbb R^N)$,
    $(u_n)$ is bounded in that space and in $L^{p^*}(\mathbb R^N)$.
    Up to a subsequence, local compactness gives
    $u_n\to u$ in $L^p_{\mathrm{loc}}$ and almost everywhere.
    On each bounded smooth domain $\Omega\subset\mathbb R^N$, extension of test functions by zero gives $f_n=\mathcal I'(u_n)|_\Omega\to0$ in $W^{-1,p'}(\Omega)$. Moreover, since $p/N+(p-1)/p^*=1/(p^*)'$, H\"older's inequality yields
    \[
    \|a|u_n|^{p-2}u_n\|_{(p^*)'}\le\|a\|_{N/p}\|u_n\|_{p^*}^{p-1}.
    \]
    Hence $g_n=|u_n|^{p^*-2}u_n-a(x)|u_n|^{p-2}u_n$ is bounded in $L^{(p^*)'}(\Omega)$ and thus in $L^1(\Omega)$.
    Following \cite[Lemmas 2.3--2.4]{Alannio}, we apply the Boccardo--Murat theorem \cite{Boccardo} locally to $-\operatorname{div}A(\nabla u_n)=f_n+g_n$. A diagonal extraction gives
    \[
    \nabla u_n\longrightarrow\nabla u
    \quad\text{almost everywhere in }\mathbb R^N.
    \]
    By continuity, $A(\nabla u_n)\to A(\nabla u)$ almost everywhere.
    On the other hand,
    \[
    \int_{\mathbb R^N}|A(\nabla u_n)|^{p'}\,dx
    \le C\int_{\mathbb R^N}|\nabla u_n|^p\,dx\le C.
    \]
    Since $p'>1$, boundedness and almost everywhere convergence
    identify the weak limit in $L^{p'}(\mathbb R^N;\mathbb R^N)$:
    \[
    A(\nabla u_n)\rightharpoonup A(\nabla u).
    \]
    Testing against $\nabla\varphi\in L^p$ gives the assertion.
    Finally, every subsequence admits a further subsequence with this
    same limit, so the asserted convergence holds for the whole sequence.
\end{dem}
\par

\begin{lemma}
Let $(u_n) \subset D^{1,p}(\mathbb{R}^{N})$ with $u_n \rightharpoonup u$ in $D^{1,p}(\mathbb{R}^{N})$. Then, {after passing to a subsequence,} there exist $\{y_i\}_{i\in \Lambda} \subset \mathbb{R}^{N}$ and numbers $\{\nu_i\}_{i\in \Lambda} \subset {(0,\infty)}$, where $\Lambda$ is an at most countable index set, such that
\[
\int_{\mathbb{R}^{N}} |u_n|^{{p^*}} \phi \, dx \to \int_{\mathbb{R}^{N}} |u|^{{p^*}} \phi \, dx + \sum_{i\in\Lambda} \phi(y_i) \nu_i, \quad \forall \phi \in C_{0}^{\infty}(\mathbb{R}^{N}).
\]
\label{lema1}
\end{lemma}
\begin{dem}
{See \cite{Lions}.} 
\end{dem}

We also consider the limiting problem
\begin{equation*}
-\Delta^H_pu=|u|^{p^*-2}u\quad\text{in }\mathbb R^N,\qquad u\in D^{1,p}(\mathbb R^N),
\leqno{(P_\infty)}
\end{equation*}
whose energy functional $\mathcal I_\infty\in C^1(D^{1,p}(\mathbb R^N),\mathbb R)$ is
\[
\mathcal{I}_\infty(u)=\frac{1}{p}\int_{\mathbb{R}^{N}} H^{p}(\nabla u)\, dx - \frac{1}{p^*}\int_{\mathbb{R}^{N}}| u|^{p^*}\, dx,
\]
that is, $\mathcal I$ with $a=0$; in particular, Lemma~\ref{lema2} applies to $\mathcal I_\infty$.

Translations and positive critical dilations $u\mapsto R^{\frac{N-p}{p}}u(R(\cdot-x_0))$, with $R>0$ and $x_0\in\mathbb R^N$, are linear isometries of $D^{1,p}(\mathbb R^N)$ and of $L^{p^*}(\mathbb R^N)$. Since $H^p$ is positively homogeneous of degree $p$ and $H^{p-1}\nabla H$ of degree $p-1$, they leave $\int_{\mathbb R^N}H^p(\nabla u)\,dx$, $\int_{\mathbb R^N}|u|^{p^*}dx$ and $\mathcal I_\infty$ invariant, and $\mathcal I_\infty'(u)\phi$ does not change when $u$ and $\phi$ are transformed simultaneously. Hence they map $(PS)_c$ sequences for $\mathcal I_\infty$ to $(PS)_c$ sequences. {Since only positive dilations are involved, no evenness of $H$ is needed here.}

{We next prove two splitting lemmas.}
\begin{lemma}
Let $(\eta_n)$ be bounded in $L^p(\mathbb R^N;\mathbb R^N)$ with $\eta_n\to0$ almost everywhere. For $A(\xi)=H^{p-1}(\xi)\nabla H(\xi)$ if $\xi\neq0$ and $A(0)=0$, we have
	$$
	\int_{\mathbb{R}^N} \left| A(\eta_n + w) - A(\eta_n) - A(w) \right|^{\frac{p}{p-1}} \, dx = o_n(1)
	$$
	for each fixed $w \in L^p(\mathbb{R}^N, {\mathbb{R}^N})$.
	\label{lema4}
\end{lemma}

\begin{dem}
By continuity of $A$, the integrand tends to zero almost everywhere. If $1<p\le2$, \eqref{eq:A-increment} gives
\[
|A(\eta_n+w)-A(\eta_n)-A(w)|^{p'}\le C|w|^p.
\]
Dominated convergence proves the claim in this case.

For $p>2$, \eqref{eq:A-increment}, the growth bound on $A$ and Young's inequality give, for every $\varepsilon>0$,
\begin{align*}
|A(\eta_n+w)-A(\eta_n)-A(w)|^{p'}
&\le C\bigl(|\eta_n|^{p-2}|w|+|w|^{p-1}\bigr)^{p'}\\
&\le \varepsilon|\eta_n|^p+C_\varepsilon|w|^p.
\end{align*}
Thus
\[
\left(|A(\eta_n+w)-A(\eta_n)-A(w)|^{p'}-\varepsilon|\eta_n|^p\right)^+
\]
converges to zero almost everywhere and is dominated by $C_\varepsilon|w|^p$. Integrating and using dominated convergence gives
\[
\limsup_{n\to\infty}\int_{\mathbb R^N}|A(\eta_n+w)-A(\eta_n)-A(w)|^{p'}\,dx
\le\varepsilon\sup_n\|\eta_n\|_p^p.
\]
Letting $\varepsilon\downarrow0$ concludes the proof.
\end{dem}

{The next lemma is a Br\'ezis--Lieb lemma \cite{BrezisLieb} for the anisotropic energy.}
\begin{lemma}
Let $(u_n)$ be bounded in $D^{1,p}(\mathbb R^N)$, let $u_0\in D^{1,p}(\mathbb R^N)$, and assume that $\nabla u_n\to\nabla u_0$ almost everywhere. Set $z_n^1=u_n-u_0$. Then
\[
\int_{\mathbb{R}^N} \left( H^p(\nabla z_n^1) - H^p(\nabla u_n) + H^p(\nabla u_0) \right) dx = o_n(1).
\]
\label{lema6}
\end{lemma}
\begin{dem}
Since $|\nabla(H^p)(\xi)|\le C|\xi|^{p-1}$, integration along segments, Young's inequality and \eqref{desig} give, for every $\varepsilon>0$,
\begin{equation}
|H^p(\xi+\eta)-H^p(\xi)-H^p(\eta)|\le\varepsilon H^p(\xi)+C_\varepsilon H^p(\eta)\qquad(\xi,\eta\in\mathbb R^N),
\label{eq:BL-energy-increment}
\end{equation}
where $C_\varepsilon$ depends only on $p$, $H$ and $\varepsilon$. Let $g_n=|H^p(\nabla u_n)-H^p(\nabla z_n^1)-H^p(\nabla u_0)|$. By \eqref{eq:BL-energy-increment} with $\xi=\nabla z_n^1$ and $\eta=\nabla u_0$, the functions $(g_n-\varepsilon H^p(\nabla z_n^1))^+$ are dominated by $C_\varepsilon H^p(\nabla u_0)\in L^1(\mathbb R^N)$ and tend to zero a.e., so their integrals tend to zero. Since $H^p(\nabla z_n^1)\le C(H^p(\nabla u_n)+H^p(\nabla u_0))$ by \eqref{desig}, we get $\limsup_n\int_{\mathbb R^N}g_n\,dx\le C\varepsilon$, with $C$ independent of $n$ and $\varepsilon$.
\end{dem}

The next lemma extracts one profile from a Palais--Smale sequence of $\mathcal I_\infty$.
\begin{lemma}
Let $(u_n)$ be a $(PS)_c$ sequence for $\mathcal I_\infty$ with $u_n\rightharpoonup0$ and $u_n\not\to0$ in $D^{1,p}(\mathbb R^N)$. Then, after passing to a subsequence, there exist $(R_n)\subset(0,\infty)$, $(x_n)\subset\mathbb R^N$ and a nontrivial solution $v_0$ of $(P_\infty)$ such that
\[
v_n(x):=R_n^{\frac{p-N}{p}}u_n\Bigl(\frac x{R_n}+x_n\Bigr)\rightharpoonup v_0\quad\text{in }D^{1,p}(\mathbb R^N),
\]
and both $\tilde w_n:=v_n-v_0$ and
\[
\omega_n(x):=u_n(x)-R_n^{\frac{N-p}{p}}v_0(R_n(x-x_n))
\]
are $(PS)_{c-\mathcal I_\infty(v_0)}$ sequences for $\mathcal I_\infty$. Moreover, $\tilde w_n\rightharpoonup0$ in $D^{1,p}(\mathbb R^N)$ and
\[
\int_{\mathbb R^N}H^p(\nabla\tilde w_n)\,dx=\int_{\mathbb R^N}H^p(\nabla u_n)\,dx-\int_{\mathbb R^N}H^p(\nabla v_0)\,dx+o_n(1).
\]
\label{lema3}
\end{lemma}
\begin{dem}
\textit{Step 1: the energy level.} Since $(u_n)$ is a $(PS)_c$ sequence for $\mathcal I_\infty$, it is bounded in $D^{1,p}(\mathbb R^N)$.  Hence $\mathcal I_\infty'(u_n)u_n\to0$, that is,
\[
\int_{\mathbb R^N}H^p(\nabla u_n)\,dx=\int_{\mathbb R^N}|u_n|^{p^*}dx+o_n(1),
\qquad\text{and}\qquad
\frac1N\int_{\mathbb R^N}H^p(\nabla u_n)\,dx\longrightarrow c.
\]
{By \eqref{desig.sob}, the left identity gives $\int_{\mathbb R^N}H^p(\nabla u_n)\,dx\le S_H^{-p^*/p}\bigl(\int_{\mathbb R^N}H^p(\nabla u_n)\,dx\bigr)^{p^*/p}+o_n(1)$, so $Nc\le S_H^{-p^*/p}(Nc)^{p^*/p}$. If $c=0$, then $\int_{\mathbb R^N}H^p(\nabla u_n)\,dx\to0$ and \eqref{desig} gives $u_n\to0$ in $D^{1,p}(\mathbb R^N)$, contrary to the hypothesis. Hence $c>0$, and dividing by $Nc$ gives $(Nc)^{p/(N-p)}\ge S_H^{N/(N-p)}$, that is,}
\begin{equation}
c\geq \frac{1}{N}S_H^{N/p}.
\label{eq1}
\end{equation}

\textit{Step 2: normalization.} Let
\[
Q_n(\lambda)=\sup_{y\in\mathbb R^N}\int_{B_\lambda^{H_0}(y)}H^p(\nabla u_n)\,dx\qquad(\lambda>0).
\]
Then $Q_n(\lambda)\to0$ as $\lambda\to0$ and $Q_n(\lambda)\to\int_{\mathbb R^N}H^p(\nabla u_n)\,dx$ as $\lambda\to\infty$. {By \eqref{eq1} and Step 1, this limit exceeds $S_H^{N/p}/2$ for all sufficiently large $n$. Moreover, $Q_n$ is nondecreasing and continuous, and the supremum defining $Q_n(\lambda)$ is attained.} Hence there exist $R_n>0$ and $x_n\in\mathbb R^N$ such that
\begin{equation}
\sup_{y\in\mathbb R^N}\int_{B^{H_0}_{R_n^{-1}}(y)}H^p(\nabla u_n)\,dx=\int_{B^{H_0}_{R_n^{-1}}(x_n)}H^p(\nabla u_n)\,dx=\frac{S_H^{N/p}}{2}.
\label{eq2}
\end{equation}
Define \[
v_n(x):=R_n^{\frac{p-N}{p}}u_n\Bigl(\frac x{R_n}+x_n\Bigr).
\] Since $x\in B_1^{H_0}(y)$ if and only if $x/R_n+x_n\in B^{H_0}_{R_n^{-1}}(x_n+y/R_n)$, the invariance by translation and positive dilatations shows that $(v_n)$ is a $(PS)_c$ sequence for $\mathcal I_\infty$ and
\begin{equation}
\sup_{y\in\mathbb R^N}\int_{B_1^{H_0}(y)}H^p(\nabla v_n)\,dx=\int_{B_1^{H_0}(0)}H^p(\nabla v_n)\,dx=\frac{S_H^{N/p}}{2}.
\label{eq:norm-vn}
\end{equation}
{By \eqref{desig} and Step 1, $C_1^p\|v_n\|^p\le\int_{\mathbb R^N}H^p(\nabla v_n)\,dx=\int_{\mathbb R^N}H^p(\nabla u_n)\,dx\to Nc$, where $\|\cdot\|$ is the usual norm of $D^{1,p}(\mathbb R^N)$.} After a subsequence, $v_n\rightharpoonup v_0$ in $D^{1,p}(\mathbb R^N)$, $v_n\to v_0$ in $L^p_{\rm loc}(\mathbb R^N)$ and a.e., and, by the proof of Lemma~\ref{lema2}, $\nabla v_n\to\nabla v_0$ a.e. By Lemma~\ref{lema2}, $v_0$ solves $(P_\infty)$.

\textit{Step 3: exclusion of concentration points.} By Lemma~\ref{lema1} and the boundedness of $(v_n)$, after a subsequence, $|v_n|^{p^*}dx\rightharpoonup\nu=|v_0|^{p^*}dx+\sum_{i\in\Lambda}\nu_i\delta_{y_i}$ and $H^p(\nabla v_n)\,dx\rightharpoonup\mu$ {weakly in the sense of measures}, both of finite total mass. Let $\mu_i=\mu(\{y_i\})$. Fix $i\in\Lambda$, let $\psi\in C_0^\infty(\mathbb R^N)$ satisfy $0\le\psi\le1$, $\psi=1$ in $B_{1/2}^{H_0}(0)$ and $\psi=0$ outside $B_1^{H_0}(0)$, and set $\varphi_\varepsilon(x)=\psi((x-y_i)/\varepsilon)$. Since $\mathcal I_\infty'(v_n)(\varphi_\varepsilon v_n)\to0$ and $A(\xi)\cdot\xi=H^p(\xi)$,
\begin{equation}
\int_{\mathbb R^N}H^{p-1}(\nabla v_n)\,v_n\langle\nabla H(\nabla v_n),\nabla\varphi_\varepsilon\rangle\,dx+\int_{\mathbb R^N}\varphi_\varepsilon H^p(\nabla v_n)\,dx-\int_{\mathbb R^N}\varphi_\varepsilon|v_n|^{p^*}dx=o_n(1).
\label{eq13}
\end{equation}
By H\"older's inequality, local $L^p$ convergence, H\"older's inequality on $B^{H_0}_\varepsilon(y_i)$ and $|\nabla\varphi_\varepsilon|\le C\varepsilon^{-1}$,
\begin{align*}
\limsup_{n\to\infty}\left|\int_{\mathbb R^N}H^{p-1}(\nabla v_n)\,v_n\langle\nabla H(\nabla v_n),\nabla\varphi_\varepsilon\rangle\,dx\right|
&\le C\left(\int_{\mathbb R^N}|v_0|^p|\nabla\varphi_\varepsilon|^pdx\right)^{\frac1p}\\
&\le C\left(\int_{B^{H_0}_\varepsilon(y_i)}|v_0|^{p^*}dx\right)^{\frac1{p^*}},
\end{align*}
because $|B^{H_0}_\varepsilon(y_i)|^{1/p-1/p^*}=C\varepsilon$; the right-hand side tends to zero as $\varepsilon\to0$. Letting $n\to\infty$ and then $\varepsilon\to0$ in \eqref{eq13} gives $\mu_i=\nu_i$. On the other hand, \eqref{desig.sob}, the subadditivity of $H$, the identity $H(\varphi_\varepsilon\nabla v_n)=\varphi_\varepsilon H(\nabla v_n)$ (valid because $\varphi_\varepsilon\ge0$) and $H(v_n\nabla\varphi_\varepsilon)\le C_2|v_n||\nabla\varphi_\varepsilon|$ yield, with no sign condition on $v_n$,
\[
S_H^{1/p}\left(\int_{\mathbb R^N}|\varphi_\varepsilon v_n|^{p^*}dx\right)^{\frac1{p^*}}\le C\left(\int_{\mathbb R^N}|v_n|^p|\nabla\varphi_\varepsilon|^pdx\right)^{\frac1p}+\left(\int_{\mathbb R^N}\varphi_\varepsilon^pH^p(\nabla v_n)\,dx\right)^{\frac1p}.
\]
Letting $n\to\infty$ and then $\varepsilon\to0$ as above gives $S_H\nu_i^{p/p^*}\le\mu_i=\nu_i$, hence $\nu_i\ge S_H^{N/p}$.
{Taking $\varepsilon=1$ and using \eqref{eq:norm-vn},}
\[
S_H^{N/p}\le\mu_i\le\int_{\mathbb R^N}{\varphi_1}\,d\mu
=\lim_{n\to\infty}\int_{\mathbb R^N}{\varphi_1} H^p(\nabla v_n)\,dx
\le\frac{S_H^{N/p}}2.
\]
This contradiction shows that $\Lambda=\varnothing$.

\textit{Step 4: $v_0\neq0$.} If $v_0=0$, Step~3 gives $\nu=0$. Take $\phi\in C_0^\infty(\mathbb R^N)$ nonnegative and equal to one on a neighborhood of $\overline{B_1^{H_0}(0)}$. Testing $\mathcal I_\infty'(v_n)\to0$ with $\phi v_n$ and using $v_n\to0$ in $L^p_{\rm loc}$ to control the term involving $\nabla\phi$ as in Step~3, we obtain
\[
\frac{S_H^{N/p}}2
\le\int_{\mathbb R^N}\phi H^p(\nabla v_n)\,dx
=\int_{\mathbb R^N}\phi|v_n|^{p^*}\,dx+o_n(1)\longrightarrow0,
\]
where the inequality follows from \eqref{eq:norm-vn}. Thus $v_0\neq0$.

\textit{Step 5: the remainder.} The sequence $\tilde w_n=v_n-v_0$ satisfies $\tilde w_n\rightharpoonup0$, $\tilde w_n\to0$ a.e. and $\nabla\tilde w_n\to0$ a.e. Lemma~\ref{lema6} and the classical Br\'ezis--Lieb lemma {\cite{BrezisLieb}} give
\[
\int_{\mathbb R^N}H^p(\nabla\tilde w_n)\,dx=\int_{\mathbb R^N}H^p(\nabla v_n)\,dx-\int_{\mathbb R^N}H^p(\nabla v_0)\,dx+o_n(1),
\qquad
\mathcal I_\infty(\tilde w_n)=\mathcal I_\infty(v_n)-\mathcal I_\infty(v_0)+o_n(1).
\]
{We now show that $(\tilde w_n)$ is a Palais--Smale sequence. Write $A(\xi)=H^{p-1}(\xi)\nabla H(\xi)$. Since $v_n=\tilde w_n+v_0$, for every $\varphi\in D^{1,p}(\mathbb R^N)$,
\begin{align*}
\bigl(\mathcal I_\infty'(v_n)-\mathcal I_\infty'(\tilde w_n)-\mathcal I_\infty'(v_0)\bigr)\varphi
&=\int_{\mathbb R^N}\bigl(A(\nabla v_n)-A(\nabla\tilde w_n)-A(\nabla v_0)\bigr)\cdot\nabla\varphi\,dx\\
&\quad-\int_{\mathbb R^N}\bigl(|v_n|^{p^*-2}v_n-|\tilde w_n|^{p^*-2}\tilde w_n-|v_0|^{p^*-2}v_0\bigr)\varphi\,dx.
\end{align*}
By H\"older's inequality, \eqref{desig.sob} and \eqref{desig}, which give $\|\varphi\|_{L^{p^*}}\le C_2S_H^{-1/p}\|\varphi\|$, the absolute value of the right-hand side is at most
\begin{multline*}
C\Bigl(\int_{\mathbb R^N}|A(\nabla v_n)-A(\nabla\tilde w_n)-A(\nabla v_0)|^{\frac p{p-1}}dx\Bigr)^{\frac{p-1}p}\|\varphi\|\\
+C\Bigl(\int_{\mathbb R^N}\bigl||v_n|^{p^*-2}v_n-|\tilde w_n|^{p^*-2}\tilde w_n-|v_0|^{p^*-2}v_0\bigr|^{\frac{p^*}{p^*-1}}dx\Bigr)^{\frac{p^*-1}{p^*}}\|\varphi\|,
\end{multline*}
with $C$ independent of $n$ and $\varphi$. The sequence $(\nabla\tilde w_n)$ is bounded in $L^p(\mathbb R^N;\mathbb R^N)$ and tends to zero a.e., so Lemma~\ref{lema4}, with $\eta_n=\nabla\tilde w_n$ and $w=\nabla v_0$, shows that the first integral tends to zero. By the Sobolev inequality, $(\tilde w_n)$ is bounded in $L^{p^*}(\mathbb R^N)$, and it tends to zero a.e.; hence the classical Br\'ezis--Lieb argument, applied to $s\mapsto|s|^{p^*-2}s$, shows that the second integral tends to zero. Taking the supremum over $\|\varphi\|\le1$,
\[
\bigl\|\mathcal I_\infty'(\tilde w_n)-\mathcal I_\infty'(v_n)+\mathcal I_\infty'(v_0)\bigr\|_{(D^{1,p}(\mathbb R^N))'}\longrightarrow0.
\]
Since $\mathcal I_\infty'(v_n)\to0$ and $\mathcal I_\infty'(v_0)=0$ by Step~2, we get $\mathcal I_\infty'(\tilde w_n)\to0$. Moreover, $\mathcal I_\infty(v_n)=\mathcal I_\infty(u_n)\to c$ by the invariance noted before Lemma~\ref{lema4}, so the energy identity above gives $\mathcal I_\infty(\tilde w_n)\to c-\mathcal I_\infty(v_0)$. Thus $(\tilde w_n)$ is a $(PS)_{c-\mathcal I_\infty(v_0)}$ sequence for $\mathcal I_\infty$.

Finally, by the definitions of $v_n$ and $\omega_n$,
\[
\omega_n(x)=R_n^{\frac{N-p}{p}}\,\tilde w_n\bigl(R_n(x-x_n)\bigr),
\]
that is, $\omega_n$ is the image of $\tilde w_n$ under the translation and positive critical dilation with $R=R_n$ and $x_0=x_n$ considered before Lemma~\ref{lema4}. These maps are isometries of $D^{1,p}(\mathbb R^N)$ that preserve $\mathcal I_\infty$ and the dual norm of $\mathcal I_\infty'$, so $(\omega_n)$ is also a $(PS)_{c-\mathcal I_\infty(v_0)}$ sequence. The same invariance gives $\int_{\mathbb R^N}H^p(\nabla v_n)\,dx=\int_{\mathbb R^N}H^p(\nabla u_n)\,dx$, and therefore we obtain the desired identity.}
\end{dem}

{Set $m_H:=\frac1NS_H^{N/p}$. Nontrivial critical points have energy at least $m_H$.}
\begin{lemma}
\label{lema:energy}
\quad
\begin{itemize}
\item[(i)] Every critical point $u$ of $\mathcal I$ satisfies $\mathcal I(u)=\frac1N\int_{\mathbb R^N}|u|^{p^*}dx\ge0$, and $\mathcal I(u)\ge m_H$ if $u\neq0$.
\item[(ii)] Every nontrivial solution $z$ of $(P_\infty)$ satisfies $\int_{\mathbb R^N}H^p(\nabla z)\,dx\ge S_H^{N/p}$. Moreover, $\mathcal I_\infty(z)=m_H$ if $z$ has one sign, and $\mathcal I_\infty(z)\ge2m_H$ if $z$ changes sign.
\end{itemize}
\end{lemma}
\begin{dem}
(i) Testing the equation with $u$ gives $\int_{\mathbb R^N}(H^p(\nabla u)+a(x)|u|^p)\,dx=\int_{\mathbb R^N}|u|^{p^*}dx$, hence $\mathcal I(u)=\bigl(\frac1p-\frac1{p^*}\bigr)\int_{\mathbb R^N}|u|^{p^*}dx$. If $u\neq0$, \eqref{desig.sob} and $a\ge0$ give
\[
S_H\left(\int_{\mathbb R^N}|u|^{p^*}dx\right)^{p/p^*}\le\int_{\mathbb R^N}H^p(\nabla u)\,dx\le\int_{\mathbb R^N}|u|^{p^*}dx,
\]
so $\int_{\mathbb R^N}|u|^{p^*}dx\ge S_H^{N/p}$, because $1-p/p^*=p/N$.

(ii) The first assertion is (i) with $a=0$, since $\int_{\mathbb R^N}H^p(\nabla z)\,dx=\int_{\mathbb R^N}|z|^{p^*}dx$. {
{Suppose first that $z\geq0$ and $z\not\equiv0$.} Then $z$ is a nonnegative weak supersolution of $-\operatorname{div}A(\nabla z)=0$, where $A(\xi)=H^{p-1}(\xi)\nabla H(\xi)$ satisfies $A(\xi)\cdot\xi=H^p(\xi)\geq C_1^p|\xi|^p$ and $|A(\xi)|\leq C|\xi|^{p-1}$ by \eqref{desig}. The weak Harnack inequality of Trudinger \cite{Trudinger} then shows that, on each ball, either $z=0$ a.e.\ or $\operatorname*{ess\,inf}z>0$; since $\mathbb R^N$ is connected and $z\not\equiv0$, $z$ is bounded below by a positive constant on every compact set, so $z>0$. {Since $z>0$,} the classification of Ciraolo, Figalli and Roncoroni \cite[Theorem 1.1, with $\Sigma=\mathbb R^N$, and Appendix A]{Ciraolo-Figalli}, which does not require $H$ to be even, shows that $z$ is an extremal of \eqref{desig.sob}; hence $\int_{\mathbb R^N}H^p(\nabla z)\,dx=\int_{\mathbb R^N}z^{p^*}dx=S_H^{N/p}$ and $\mathcal I_\infty(z)=m_H$. {If $z\leq0$ and $z\not\equiv0$, then $-z\geq0$, $-z\not\equiv0$, solves the limiting equation associated with $\widehat H(\xi):=H(-\xi)$, which satisfies $(H_1)$--$(H_3)$ and has $S_{\widehat H}=S_H$ by the bijection $w\mapsto-w$; the previous case applied to $\widehat H$ gives again $\mathcal I_\infty(z)=m_H$.} If $z$ changes sign, let $z^+=\max\{z,0\}$ and $z^-=\max\{-z,0\}$. Testing the equation with $z^+$ and with $-z^-$, and using $\nabla z^+=\mathbf 1_{\{z>0\}}\nabla z$, $\nabla(-z^-)=\mathbf 1_{\{z<0\}}\nabla z$ and $A(\xi)\cdot\xi=H^p(\xi)$, we obtain
\[
\int_{\mathbb R^N}H^p(\nabla z^+)\,dx=\int_{\mathbb R^N}(z^+)^{p^*}dx,
\qquad
\int_{\mathbb R^N}H^p(\nabla(-z^-))\,dx=\int_{\mathbb R^N}(z^-)^{p^*}dx.
\]
As in (i), applied to $z^+$ and to $-z^-$, each right-hand side is at least $S_H^{N/p}$, and therefore $\mathcal I_\infty(z)=\frac1N\int_{\mathbb R^N}|z|^{p^*}dx\ge2m_H$.}
\end{dem}

{The Euclidean version of the following result, with $a\in L^{N/p}(\mathbb R^N)$ and $1<p<N$, is due to Mercuri and Willem \cite[Theorem 5.2]{MercuriWillem}; see also \cite{Struwe,Alves}, and \cite{Ciraolo} for the anisotropic functional without potential.}

\begin{theorem}[Energy decomposition for Palais--Smale sequences]
Let $(u_n)$ be a $(PS)_c$ sequence for $\mathcal I$ with $u_n\rightharpoonup u_0$ in $D^{1,p}(\mathbb R^N)$. Then $u_0$ is a weak solution of the equation in $(P)$ and, after passing to a subsequence, one of the following alternatives holds:
\begin{itemize}
\item[a)] $u_n\to u_0$ in $D^{1,p}(\mathbb R^N)$;
\item[b)] there exist $k\in\mathbb N$ and nontrivial solutions $z_0^1,\dots,z_0^k$ of $(P_\infty)$ such that
\[
\int_{\mathbb R^N}H^p(\nabla u_n)\,dx\to\int_{\mathbb R^N}H^p(\nabla u_0)\,dx+\sum_{j=1}^k\int_{\mathbb R^N}H^p(\nabla z_0^j)\,dx,
\qquad
\mathcal I(u_n)\to\mathcal I(u_0)+\sum_{j=1}^k\mathcal I_\infty(z_0^j).
\]
\end{itemize}
\label{teo1}
\end{theorem}
\begin{dem}
\textit{The potential term.} If $u_n\rightharpoonup u_0$ in $D^{1,p}(\mathbb R^N)$, then
\begin{equation}
\sup_{\|\varphi\|_{D^{1,p}}\le1}\left|\int_{\mathbb R^N}a(x)\bigl(|u_n|^{p-2}u_n-|u_0|^{p-2}u_0\bigr)\varphi\,dx\right|\longrightarrow0.
\label{eq:pot-compact}
\end{equation}

{Indeed, fix $\varepsilon>0$. Since $N/p<\infty$, bounded functions with compact support are dense in $L^{N/p}(\mathbb R^N)$. We may therefore choose a bounded function $b$ and a ball $B\subset\mathbb R^N$ such that $b=0$ outside $B$ and $\|a-b\|_{L^{N/p}}<\varepsilon$. We write $a=(a-b)+b$ and estimate the two corresponding integrals, uniformly in $\varphi$ with $\|\varphi\|_{D^{1,p}}\le1$.

Weakly convergent sequences are bounded, so $(u_n)$ is bounded in $D^{1,p}(\mathbb R^N)$. By \eqref{desig.sob} and \eqref{desig}, $\|v\|_{L^{p^*}}\le C_2S_H^{-1/p}\|v\|_{D^{1,p}}$ for every $v\in D^{1,p}(\mathbb R^N)$. In this paragraph, $C$ denotes a constant independent of $n$, $\varphi$, $\varepsilon$ and $b$.

Since $p/N+(p-1)/p^*+1/p^*=p/N+p/p^*=1$, H\"older's inequality with exponents $N/p$, $p^*/(p-1)$ and $p^*$ gives
\begin{align*}
\Bigl|\int_{\mathbb R^N}(a-b)\bigl(|u_n|^{p-2}u_n-|u_0|^{p-2}u_0\bigr)\varphi\,dx\Bigr|
&\le\|a-b\|_{L^{N/p}}\bigl(\|u_n\|_{L^{p^*}}^{p-1}+\|u_0\|_{L^{p^*}}^{p-1}\bigr)\|\varphi\|_{L^{p^*}}\\
&\le C\varepsilon.
\end{align*}

For $v\in D^{1,p}(\mathbb R^N)$, H\"older's inequality with $1/p=1/p^*+1/N$ gives
\[
\|v\|_{L^p(B)}\le|B|^{1/N}\|v\|_{L^{p^*}}\le C_2S_H^{-1/p}|B|^{1/N}\|v\|_{D^{1,p}}.
\]
If $p\ge2$, the map $t\mapsto|t|^{p-2}t$ is $C^1$ on $\mathbb R$ with derivative $(p-1)|t|^{p-2}$, and the mean value theorem yields
\[
\bigl||s|^{p-2}s-|t|^{p-2}t\bigr|\le(p-1)(|s|+|t|)^{p-2}|s-t|\qquad\text{for all }s,t\in\mathbb R.
\]
Hence, by H\"older's inequality with exponents $p/(p-2)$, $p$ and $p$ (for $p=2$, the factor with exponent $p-2$ is absent and the Cauchy--Schwarz inequality suffices),
\begin{align*}
\Bigl|\int_{\mathbb R^N}b\bigl(|u_n|^{p-2}u_n-|u_0|^{p-2}u_0\bigr)\varphi\,dx\Bigr|
&\le(p-1)\|b\|_{L^\infty}\int_B(|u_n|+|u_0|)^{p-2}|u_n-u_0||\varphi|\,dx\\
&\le(p-1)\|b\|_{L^\infty}\bigl\||u_n|+|u_0|\bigr\|_{L^p(B)}^{p-2}\|u_n-u_0\|_{L^p(B)}\|\varphi\|_{L^p(B)}\\
&\le C_B\|b\|_{L^\infty}\|u_n-u_0\|_{L^p(B)},
\end{align*}
where $C_B$ depends only on $N$, $p$, $C_2$, $S_H$, $|B|$ and a bound for $\|u_n\|_{D^{1,p}}$.
{If $1<p<2$, {the elementary inequality} (\eqref{eq:A-increment} for $H(\xi)=|\xi|$ in one variable) gives $\bigl||s|^{p-2}s-|t|^{p-2}t\bigr|\le C|s-t|^{p-1}$, and H\"older's inequality with exponents $p/(p-1)$ and $p$ bounds the same integral by $C\|b\|_{L^\infty}\|u_n-u_0\|_{L^p(B)}^{p-1}\|\varphi\|_{L^p(B)}\le C_B\|b\|_{L^\infty}\|u_n-u_0\|_{L^p(B)}^{p-1}$.} The estimate for $\|v\|_{L^p(B)}$ shows that the restriction map $D^{1,p}(\mathbb R^N)\to W^{1,p}(B)$ is continuous, and $W^{1,p}(B)\hookrightarrow L^p(B)$ is compact by the Rellich--Kondrachov theorem. Since compact operators map weakly convergent sequences into strongly convergent ones, $u_n\to u_0$ in $L^p(B)$.

Therefore, the left-hand side of \eqref{eq:pot-compact} is at most $C\varepsilon+C_B\|b\|_{L^\infty}\|u_n-u_0\|_{L^p(B)}{^{\min\{1,p-1\}}}$. Hence its $\limsup$ is at most $C\varepsilon$, and $\varepsilon>0$ is arbitrary.}

 By Lemma~\ref{lema2}, \eqref{eq:pot-compact} and the weak convergence of $|u_n|^{p^*-2}u_n$ to $|u_0|^{p^*-2}u_0$ in $L^{p^*/(p^*-1)}(\mathbb R^N)$, which follows from boundedness and a.e. convergence, we may pass to the limit in $\mathcal I'(u_n)\psi\to0$. Thus $u_0$ solves the equation in $(P)$.

Assume that a) fails, and let $z_n^1=u_n-u_0$,
{so that $z_n^1\rightharpoonup0$ in $D^{1,p}(\mathbb R^N)$ and $z_n^1\not\to0$ in $D^{1,p}(\mathbb R^N)$. By the proof of Lemma~\ref{lema2}, after a subsequence, $\nabla u_n\to\nabla u_0$ a.e. in $\mathbb R^N$.}
Lemma~\ref{lema6}, the classical Br\'ezis--Lieb lemma {\cite{BrezisLieb}} and $\int_{\mathbb R^N}a(x)|u_n|^p\,dx\to\int_{\mathbb R^N}a(x)|u_0|^p\,dx$, which holds because $|u_n|^p\rightharpoonup|u_0|^p$ in $L^{p^*/p}(\mathbb R^N)=(L^{N/p}(\mathbb R^N))'$, give
\begin{equation}
\begin{aligned}
\int_{\mathbb R^N}H^p(\nabla z_n^1)\,dx&=\int_{\mathbb R^N}H^p(\nabla u_n)\,dx-\int_{\mathbb R^N}H^p(\nabla u_0)\,dx+o_n(1),\\
\mathcal I_\infty(z_n^1)&=\mathcal I(u_n)-\mathcal I(u_0)+o_n(1).
\end{aligned}
\label{eq38}
\end{equation}
Lemma~\ref{lema4}{, the Br\'ezis--Lieb argument for $s\mapsto|s|^{p^*-2}s$ used in Step~5 of the proof of Lemma~\ref{lema3},} and \eqref{eq:pot-compact} give $\mathcal I_\infty'(z_n^1)=\mathcal I'(u_n)-\mathcal I'(u_0)+o_n(1)$ in $(D^{1,p}(\mathbb R^N))'$. Hence $(z_n^1)$ is a $(PS)_{c-\mathcal I(u_0)}$ sequence for $\mathcal I_\infty$. {Since $(z_n^1)$ satisfies the hypotheses of Lemma~\ref{lema3}, that lemma gives a nontrivial solution $z_0^1$ of $(P_\infty)$ and a $(PS)_{c-\mathcal I(u_0)-\mathcal I_\infty(z_0^1)}$ sequence $\tilde w_n$ for $\mathcal I_\infty$, which we denote by $\tilde z_n^2$, such that $\tilde z_n^2\rightharpoonup0$ in $D^{1,p}(\mathbb R^N)$ and
\[
\int_{\mathbb R^N}H^p(\nabla\tilde z_n^2)\,dx=\int_{\mathbb R^N}H^p(\nabla z_n^1)\,dx-\int_{\mathbb R^N}H^p(\nabla z_0^1)\,dx+o_n(1).
\]
Moreover, $\mathcal I_\infty(\tilde z_n^2)=c-\mathcal I(u_0)-\mathcal I_\infty(z_0^1)+o_n(1)$ and $\mathcal I(u_n)=c+o_n(1)$. Suppose that, for some $k\ge2$,} we have nontrivial solutions $z_0^1,\dots,z_0^{k-1}$ of $(P_\infty)$ and a Palais--Smale sequence $(\tilde z_n^k)$ for $\mathcal I_\infty$ with $\tilde z_n^k\rightharpoonup0$ {in $D^{1,p}(\mathbb R^N)$} and
\begin{align}
\int_{\mathbb R^N}H^p(\nabla\tilde z_n^k)\,dx&=\int_{\mathbb R^N}H^p(\nabla u_n)\,dx-\int_{\mathbb R^N}H^p(\nabla u_0)\,dx-\sum_{j=1}^{k-1}\int_{\mathbb R^N}H^p(\nabla z_0^j)\,dx+o_n(1),
\label{eq44}\\
\mathcal I_\infty(\tilde z_n^k)&=\mathcal I(u_n)-\mathcal I(u_0)-\sum_{j=1}^{k-1}\mathcal I_\infty(z_0^j)+o_n(1).
\label{eq45}
\end{align}
If $\tilde z_n^k\to0$ {in $D^{1,p}(\mathbb R^N)$, the procedure terminates; otherwise, Lemma~\ref{lema3} applied} to $(\tilde z_n^k)$ gives a nontrivial solution $z_0^k$ of $(P_\infty)$, and its sequence $\tilde w_n$, which we denote by $\tilde z_n^{k+1}$, satisfies the same properties with $k+1$ in place of $k$.

By Lemma~\ref{lema:energy}\,(ii), $\int_{\mathbb R^N}H^p(\nabla z_0^j)\,dx\ge S_H^{N/p}$ for every $j$. Since the left-hand side of \eqref{eq44} is nonnegative and $(\int_{\mathbb R^N}H^p(\nabla u_n)\,dx)$ is bounded, the iteration stops after finitely many steps, that is, $\tilde z_n^{k+1}\to0$ in $D^{1,p}(\mathbb R^N)$ for some $k\ge1$. Letting $n\to\infty$ in \eqref{eq44} and \eqref{eq45}, with $k+1$ in place of $k$, gives b).
\end{dem}

\begin{corollary}
The functional $\mathcal I$ satisfies the Palais--Smale condition at every level $c\in(0,m_H)\cup(m_H,2m_H)$.
\label{corol2}
\end{corollary}
\begin{dem}
Let $(u_n)$ be a $(PS)_c$ sequence for $\mathcal I$. Since
\[
\frac1N\int_{\mathbb R^N}\bigl(H^p(\nabla u_n)+a(x)|u_n|^p\bigr)\,dx=\mathcal I(u_n)-\frac1{p^*}\mathcal I'(u_n)u_n\le c+1+o_n(1)\|u_n\|,
\]
$(u_n)$ is bounded, and after a subsequence $u_n\rightharpoonup u_0$. If alternative b) of Theorem~\ref{teo1} held, Lemma~\ref{lema:energy} would give $\mathcal I(u_0)\ge0$ and
\[
c=\mathcal I(u_0)+\sum_{j=1}^k\mathcal I_\infty(z_0^j)\ge k\,m_H .
\]
This is impossible if $c<m_H$, and it forces $k=1$ if $c<2m_H$. If $k=1$ and $u_0=0$, then $c=\mathcal I_\infty(z_0^1)$, which equals $m_H$ or is at least $2m_H$ by Lemma~\ref{lema:energy}\,(ii). If $k=1$ and $u_0\neq0$, then $c\ge\mathcal I(u_0)+m_H\ge2m_H$ by Lemma~\ref{lema:energy}\,(i). Each case contradicts $c\in(m_H,2m_H)$. Hence alternative a) holds.
\end{dem}

{Let $f:D^{1,p}(\mathbb R^N)\to\mathbb R$ and $M\subset D^{1,p}(\mathbb R^N)$ be the functional and the manifold}
\[
f(u)=\int_{\mathbb{R}^N}\bigl(H^p(\nabla u)+a(x)|u|^p\bigr)\,dx,
\qquad
M=\left\{u\in D^{1,p}(\mathbb R^N):\int_{\mathbb R^N}|u|^{p^*}dx=1\right\}.
\]
\begin{lemma}
Let $(u_n)\subset M$ satisfy $f(u_n)\to c>0$ and $f'|_M(u_n)\to0$. Then $v_n:=c^{\frac{N-p}{p^2}}u_n$ satisfies
\[
\mathcal I(v_n)\to\frac1Nc^{N/p}
\qquad\text{and}\qquad
\mathcal I'(v_n)\to0.
\]
In particular, if $c\in(S_H,2^{p/N}S_H)$, then $(u_n)$ has a subsequence converging in $D^{1,p}(\mathbb R^N)$ to a critical point of $f|_M$ at level $c$.
\label{claim3.15}
\end{lemma}
\begin{dem}
By homogeneity, $\mathcal I(v_n)=\frac1pc^{\frac{N-p}{p}}f(u_n)-\frac1{p^*}c^{N/p}\to\bigl(\frac1p-\frac1{p^*}\bigr)c^{N/p}=\frac1Nc^{N/p}$.
    {    For the derivative, recall that
    \[
    T_{u_n}M=\left\{\varphi\in D^{1,p}:\int|u_n|^{p^*-2}u_n\varphi\,dx=0\right\}.
    \]
    {For any test function $\varphi\in D^{1,p}$, the vector
    $\varphi-u_n\int|u_n|^{p^*-2}u_n\varphi\,dx$ belongs to $T_{u_n}M$. Indeed, since $\|u_n\|_{p^*}=1$,
    \[
    \int|u_n|^{p^*-2}u_n\Bigl(\varphi-u_n\int|u_n|^{p^*-2}u_n\varphi\,dx\Bigr)dx
    =\Bigl(1-\int|u_n|^{p^*}dx\Bigr)\int|u_n|^{p^*-2}u_n\varphi\,dx=0.
    \]
    The associated projections are uniformly bounded. By H\"older's inequality with exponents $p^*/(p^*-1)$ and $p^*$, $\|u_n\|_{p^*}=1$, \eqref{desig.sob} and \eqref{desig},
    \[
    \Bigl|\int|u_n|^{p^*-2}u_n\varphi\,dx\Bigr|\le\|u_n\|_{p^*}^{p^*-1}\|\varphi\|_{p^*}\le C_2S_H^{-1/p}\|\varphi\|_{D^{1,p}}.
    \]
    Moreover, $(u_n)$ is bounded in $D^{1,p}$ by coercivity of $f$. Therefore
    \[
    \Bigl\|\varphi-u_n\int|u_n|^{p^*-2}u_n\varphi\,dx\Bigr\|_{D^{1,p}}
    \le\bigl(1+C_2S_H^{-1/p}\|u_n\|_{D^{1,p}}\bigr)\|\varphi\|_{D^{1,p}}
    \le C\|\varphi\|_{D^{1,p}},
    \]
    with $C$ independent of $n$ and $\varphi$.}
    Evaluating the constrained derivative on this vector and using $f'(u_n)u_n=pf(u_n)$ gives
    \[
    \left|\frac1p f'(u_n)\varphi
    -f(u_n)\int|u_n|^{p^*-2}u_n\varphi\,dx\right|
    \le o_n(1)\|\varphi\|_{D^{1,p}}.
    \]
    Positive homogeneity and the identity
    $\frac{N-p}{p^2}(p^*-p)=1$ imply
    \[
    \begin{aligned}
    |\mathcal I'(v_n)\varphi|
    &=c^{\frac{N-p}{p^2}(p-1)}
    \left|\frac1p f'(u_n)\varphi
    -c\int|u_n|^{p^*-2}u_n\varphi\,dx\right|\\
    &\le C\bigl(o_n(1)+|f(u_n)-c|\bigr)\|\varphi\|_{D^{1,p}}.
    \end{aligned}
    \]
    Taking the supremum over $\|\varphi\|_{D^{1,p}}\le1$ proves convergence to zero in $(D^{1,p})'$.
    }
For the last assertion, note that $\frac1Nc^{N/p}\in(m_H,2m_H)$ when $c\in(S_H,2^{p/N}S_H)$. By Corollary~\ref{corol2}, a subsequence of $(v_n)$ converges in $D^{1,p}(\mathbb R^N)$; hence so does the corresponding subsequence of $(u_n)$, and its limit lies in $M$, has energy $c$ and is a critical point of $f|_M$ by continuity.
\end{dem}
\par

\section{Existence of positive solutions for (P)}

{Let $\Phi_{\delta, y} \in D^{1,p}(\mathbb{R}^N)$ be the function}
$$\Phi_{\delta, y} (x) \coloneq {S_H^{-\frac{N-p}{p^2}}}\left( \frac{\delta^{\frac{1}{p-1}} \left( N^{1/p} \left(\frac{N-p}{p-1}\right)^{\frac{p-1}{p}} \right)}{\delta^{\frac{p}{p-1}} + \hat{H}_0(x-y)^{\frac{p}{p-1}}} \right)^{\frac{N-p}{p}}, \quad \text{with } \delta > 0, \quad x, y \in \mathbb{R}^N$$
{which, by \cite[Theorem 1.1]{Ciraolo-Figalli} (see also \cite{Le} for this form of the profiles when $H$ is not even), satisfies}
\begin{itemize}
    \item ${\displaystyle\int_{\mathbb R^N} H^p(\nabla\Phi_{\delta,y})\,dx=S_H}$
    \item ${\displaystyle\int_{\mathbb R^N}|\Phi_{\delta,y}|^{p^*}\,dx=1}$
\end{itemize}

\begin{theorem}
    {Let $a:\mathbb R^N\to[0,\infty)$ satisfy $(a_1)$--$(a_2)$ of Theorem~\ref{thm:main-existence}.}
    Then there exists a nonnegative critical point $\tilde{u}_0 \in M$ of the functional $f|_M$ with
    \[ S_H<f(\tilde{u}_0)<2^{p/N}S_H. \]
    \label{teo2}
\end{theorem}

\begin{remark}
{The functions $\Phi_{\delta,y}$ are positive, so they belong to $\Sigma:=\{u\in D^{1,p}(\mathbb R^N):u\ge0\}$. Moreover, $\Phi_{1,0}$ is bounded and, since $\hat H_0(x)\ge|x|\min_{|e|=1}\hat H_0(e)$, it satisfies $\Phi_{1,0}(x)\le C|x|^{-\frac{N-p}{p-1}}$ for large $|x|$.}
\end{remark}

\begin{lemma} 
    {For each $y \in \mathbb{R}^N$,}
    \begin{enumerate}
        \item $\|\Phi_{\delta, y}\|_{{W^{1, \infty}}(\mathbb{R}^N)} \to \infty$, as $\delta \to 0$
        \item $\|\Phi_{\delta, y}\|_{{W^{1, \infty}}(\mathbb{R}^N)} \to 0$, as $\delta \to \infty$
    \end{enumerate}
    \label{lema7}
\end{lemma}

\begin{dem}
{Positive homogeneity of $\hat H_0$ and the explicit formula for the bubbles give
\[
\Phi_{\delta,y}(x)=\delta^{-\frac{N-p}{p}}
\Phi_{1,0}\left(\frac{x-y}{\delta}\right),
\qquad
\nabla\Phi_{\delta,y}(x)=\delta^{-N/p}
\nabla\Phi_{1,0}\left(\frac{x-y}{\delta}\right).
\]
The explicit formula also shows that $\Phi_{1,0}$ and its gradient are bounded, and that both of their $L^\infty$ norms are positive. Indeed, the gradient is bounded in magnitude by
\[
C\frac{\hat H_0(x)^{1/(p-1)}}
{(1+\hat H_0(x)^{p/(p-1)})^{N/p}},
\]
which tends to zero both at the origin and at infinity. Consequently,
\[
\|\Phi_{\delta,y}\|_\infty
=\delta^{-\frac{N-p}{p}}\|\Phi_{1,0}\|_\infty,
\qquad
\|\nabla\Phi_{\delta,y}\|_\infty
=\delta^{-N/p}\|\nabla\Phi_{1,0}\|_\infty.
\]
These identities prove (1) and (2).

}
\end{dem}

\begin{lemma}
{Let $a\in L^{N/p}(\mathbb R^N)$. Then
\begin{itemize}
\item[a)] $\displaystyle\sup_{y\in\mathbb R^N}\int_{\mathbb R^N}a(x)|\Phi_{\delta,y}|^p\,dx\to0$ as $\delta\to0$ and as $\delta\to\infty$;
\item[b)] for every $0<d<D<\infty$, $\displaystyle\sup_{\delta\in[d,D]}\int_{\mathbb R^N}a(x)|\Phi_{\delta,y}|^p\,dx\to0$ as $|y|\to\infty$.
\end{itemize}
In particular, for each $\varepsilon>0$ there exist $\underline\delta=\underline\delta(\varepsilon)>0$ and $\overline\delta=\overline\delta(\varepsilon)>0$ such that
\[
\sup_{y\in\mathbb R^N}f(\Phi_{\delta,y})<S_H+\varepsilon\quad\text{for all }\delta\in(0,\underline\delta]\cup[\overline\delta,\infty).
\]}
    \label{lema9}
\end{lemma}
\begin{dem}
{Since $\int_{\mathbb R^N}H^p(\nabla\Phi_{\delta,y})\,dx=S_H$, we have $f(\Phi_{\delta,y})=S_H+\int_{\mathbb R^N}a(x)|\Phi_{\delta,y}|^p\,dx$, so the last assertion follows from a). For $b\in L^\infty(\mathbb R^N)$ with compact support, H\"older's inequality with the conjugate exponents $N/p$ and $p^*/p$ and $|\Phi_{\delta,y}|_{p^*}=1$ give
\[
\sup_{\delta>0,\,y\in\mathbb R^N}\left|\int_{\mathbb R^N}a(x)|\Phi_{\delta,y}|^p\,dx-\int_{\mathbb R^N}b(x)|\Phi_{\delta,y}|^p\,dx\right|\le\|a-b\|_{L^{N/p}}.
\]
Since such functions are dense in $L^{N/p}(\mathbb R^N)$, it suffices to prove a) and b) with $a$ replaced by $b$. Recall from Lemma~\ref{lema7} that $\Phi_{\delta,y}(x)=\delta^{-(N-p)/p}\Phi_{1,0}((x-y)/\delta)$.

 Fix $R>0$ and split $\mathbb R^N$ into the Euclidean ball $B_{R\delta}(y)=y+\delta B_R(0)$ and its complement $y+\delta\{|z|\ge R\}$. On the ball we use $|b|\le\|b\|_\infty$ and the first identity above:
\[
\int_{B_{R\delta}(y)}|b||\Phi_{\delta,y}|^p\,dx\le\|b\|_\infty\int_{B_{R\delta}(y)}|\Phi_{\delta,y}|^p\,dx=\|b\|_\infty\,\delta^p\int_{B_R(0)}|\Phi_{1,0}|^p\,dz.
\]
On the complement we use H\"older's inequality with the conjugate exponents $N/p$ and $p^*/p$ (note that $p/N+p/p^*=1$) and the second identity:
\[
\int_{\mathbb R^N\setminus B_{R\delta}(y)}|b||\Phi_{\delta,y}|^p\,dx\le\|b\|_{L^{N/p}}\left(\int_{\mathbb R^N\setminus B_{R\delta}(y)}|\Phi_{\delta,y}|^{p^*}dx\right)^{p/p^*}=\|b\|_{L^{N/p}}\left(\int_{\{|z|\ge R\}}|\Phi_{1,0}|^{p^*}dz\right)^{p/p^*}.
\]
Both bounds are independent of $y$. Now let $\varepsilon>0$. Since $\Phi_{1,0}\in L^{p^*}(\mathbb R^N)$, we first choose $R$ so large that the second bound is less than $\varepsilon/2$. With $R$ fixed, the first bound is a constant multiple of $\delta^p$, so it is less than $\varepsilon/2$ for all sufficiently small $\delta>0$. For such $\delta$, $\sup_{y\in\mathbb R^N}\int_{\mathbb R^N}|b||\Phi_{\delta,y}|^p\,dx<\varepsilon$. 

 By the scaling identity, $|\Phi_{\delta,y}(x)|\le\delta^{-(N-p)/p}\|\Phi_{1,0}\|_\infty$ for every $x\in\mathbb R^N$. Hence, since $b\in L^1(\mathbb R^N)$,
\[
\int_{\mathbb R^N}|b||\Phi_{\delta,y}|^p\,dx\le\|\Phi_{1,0}\|_\infty^p\,\delta^{-(N-p)}\int_{\mathbb R^N}|b|\,dx=\|b\|_{L^1}\|\Phi_{1,0}\|_\infty^p\,\delta^{-(N-p)}.
\]
The right-hand side does not depend on $y$ and tends to zero as $\delta\to\infty$, because $N>p$.}

If $b$ vanishes outside a compact set $K$ and $\delta\in[d,D]$, then
\[
\int_{\mathbb R^N}|b||\Phi_{\delta,y}|^p\,dx\le\|b\|_{L^1}\,d^{-(N-p)}\sup_{|z|\ge\operatorname{dist}(y,K)/D}|\Phi_{1,0}(z)|^p\longrightarrow0\quad\text{as }|y|\to\infty,
\]
by the decay of $\Phi_{1,0}$ recorded in the preceding remark. This proves a) and b).
\end{dem}

\begin{lemma}
    Assume that $|a|_{L^{N/p}(\mathbb{R}^N)} < {S_H} (2^{p/N} - 1)$. Then
    $$ f(\Phi_{\delta, y}) < 2^{p/N} S_H, \quad \forall y \in \mathbb{R}^N \quad \text{and} \quad \forall \delta > 0. $$
    \label{lema10}
\end{lemma}

\begin{dem}
    {By H\"older's inequality,}
    \begin{eqnarray*}
        f(\Phi_{\delta, y}) &=& {S_H} + \int_{\mathbb{R}^N} a(x) {|\Phi_{\delta, y}|^p} \, dx\\ 
        &\le& {S_H} + |a|_{L^{N/p}(\mathbb{R}^N)} \left( \int_{\mathbb{R}^N} |\Phi_{\delta, y}|^{p^*} \, dx \right)^{p/p^*} \\
        &<& {S_H} + {S_H} (2^{p/N} - 1) \\
        &=& {S_H} 2^{p/N}
    \end{eqnarray*}
    {Hence, for all $y \in \mathbb{R}^N$ and $\delta > 0$,}
    $$ f(\Phi_{\delta, y}) < 2^{p/N} {S_H}.$$
\end{dem}

\begin{remark}
{The smallness assumption $(a_2)$ is used only through Lemma~\ref{lema10}, that is, to bound $f$ on the initial family of bubbles. The proof of Theorem~\ref{teo2} therefore remains valid if $(a_2)$ is replaced by
\[
\sup_{\delta>0,\,y\in\mathbb R^N}\int_{\mathbb R^N}a(x)|\Phi_{\delta,y}|^p\,dx<S_H(2^{p/N}-1),
\]
which is implied by $(a_2)$ through H\"older's inequality.}

This condition is strictly weaker than $(a_2)$. Choose $a_0\in C_c^\infty(\mathbb R^N)$ nonnegative and nontrivial, scaled so that $\|a_0\|_{L^{N/p}(\mathbb R^N)}=S_H(2^{p/N}-1)$. For every $\delta>0$ and $y\in\mathbb R^N$,
\[
\int_{\mathbb R^N}a_0(x)|\Phi_{\delta,y}|^p\,dx
<\|a_0\|_{L^{N/p}(\mathbb R^N)}.
\]
Indeed, equality in H\"older's inequality would require $a_0^{N/p}$ to be proportional to $|\Phi_{\delta,y}|^{p^*}$ almost everywhere, which is impossible since the bubble is positive outside the support of $a_0$.

The integral depends continuously on $(\delta,y)$ by continuity of translations and dilations in $L^{p^*}(\mathbb R^N)$ and H\"older's inequality. By Lemma~\ref{lema9}, it tends to zero as the parameters leave compact subsets of $(0,\infty)\times\mathbb R^N$. Its positive supremum is therefore attained, so the strict inequality persists after taking the supremum. Hence, for $t>1$ sufficiently close to one, $a=ta_0$ satisfies
\[
\sup_{\delta>0,\,y\in\mathbb R^N}
\int_{\mathbb R^N}a(x)|\Phi_{\delta,y}|^p\,dx
<S_H(2^{p/N}-1)<\|a\|_{L^{N/p}(\mathbb R^N)}.
\]
The conclusion of Theorem~\ref{thm:main-existence} thus extends to these potentials.
\label{rem:weaker-smallness}
\end{remark}

{Let}
$$ \sigma(x)=\begin{cases}0,&H_0(x)<1,\\1,&H_0(x)\geq1.\end{cases} $$
{Recall that $\hat H_0(x)=H_0(-x)$. Define
\[
\alpha(u)=(\beta(u),\gamma(u))
=\frac1{S_H}\int_{\mathbb R^N}
\bigl(\nabla\hat H_0(x),\sigma(x)\bigr)H^p(\nabla u)\,dx,
\]
where
\[
\beta(u)=\frac1{S_H}\int_{\mathbb R^N}\nabla\hat H_0(x)H^p(\nabla u)\,dx,
\qquad
\gamma(u)=\frac1{S_H}\int_{\mathbb R^N}\sigma(x)H^p(\nabla u)\,dx.
\]
{We set $\nabla\hat H_0(0)=0$. This weight is bounded, being homogeneous of degree zero and continuous away from the origin, so $\alpha$ is well defined; it is continuous because $u\mapsto H^p(\nabla u)$ is continuous from $D^{1,p}(\mathbb R^N)$ into $L^1(\mathbb R^N)$.}

\medskip
\noindent\textbf{Choice of the barycenter.}
When $H(\xi)=|\xi|$, we have $\hat H_0(x)=|x|$ and
$\nabla\hat H_0(x)=x/|x|$ for $x\neq0$. Thus
\[
\beta(u)=\frac1S\int_{\mathbb R^N}\frac{x}{|x|}|\nabla u|^p\,dx,
\]
which recovers the classical directional barycenter, and for $p=2$ the Benci--Cerami construction \cite{Benci}.

\begin{lemma}
{For every $\delta>0$, $\beta(\Phi_{\delta,0})=0$.
Moreover, for every $\varepsilon>0$,
\[
\sup_{|y|\geq\varepsilon}
\left|\beta(\Phi_{\delta,y})-\nabla\hat H_0(y)\right|\longrightarrow0
\quad\text{as }\delta\to0.
\]}
\label{lema11}
\end{lemma}
\begin{dem}
{The profile is decreasing as a function of $\hat H_0(x)$. The identity
$H(-\nabla\hat H_0(x))=1$ shows that $H^p(\nabla\Phi_{\delta,0})$ is constant on each level surface $\{\hat H_0=r\}$.
On this surface the outward unit normal is
$\nabla\hat H_0/|\nabla\hat H_0|$, and the divergence theorem yields
\[
\int_{\{\hat H_0=r\}}\frac{\nabla\hat H_0(x)}{|\nabla\hat H_0(x)|}\,dS=0.
\]
{Since $\nabla\hat H_0$ is bounded and $H^p(\nabla\Phi_{\delta,0})\in L^1(\mathbb R^N)$, the coarea formula applied componentwise therefore gives}
\[
\begin{aligned}
S_H\beta(\Phi_{\delta,0})
&=\int_0^\infty\left(\int_{\{\hat H_0=r\}}
H^p(\nabla\Phi_{\delta,0}(x))
\frac{\nabla\hat H_0(x)}{|\nabla\hat H_0(x)|}\,dS\right)dr=0.
\end{aligned}
\]

For the concentration assertion, translation and normalization give
\[
\beta(\Phi_{\delta,y})-\nabla\hat H_0(y)
=\frac1{S_H}\int_{\mathbb R^N}
\bigl(\nabla\hat H_0(y+x)-\nabla\hat H_0(y)\bigr)
H^p(\nabla\Phi_{\delta,0}(x))\,dx.
\]
{Since $\hat H_0$ is of class $C^2(\mathbb R^N\setminus\{0\})$ and positively homogeneous of degree one (Section 2), $D^2\hat H_0$ is homogeneous of degree $-1$, so $|D^2\hat H_0(z)|\le {C}|z|^{-1}$ for $z\neq0$, where ${C}=\max_{|e|=1}|D^2\hat H_0(e)|$. For $0<\rho<\varepsilon/2$, $|y|\geq\varepsilon$ and $|x|<\rho$, the segment $\{y+tx:t\in[0,1]\}$ satisfies $|y+tx|\ge|y|/2$, and the mean value theorem gives
\[
|\nabla\hat H_0(y+x)-\nabla\hat H_0(y)|\le\sup_{t\in[0,1]}|D^2\hat H_0(y+tx)|\,|x|\le 2{C}\frac{|x|}{|y|}\le 2{C}\frac{\rho}{\varepsilon}.
\]}
Splitting the integral into $|x|<\rho$ and $|x|\geq\rho$, we obtain
\[
\sup_{|y|\geq\varepsilon}|\beta(\Phi_{\delta,y})-\nabla\hat H_0(y)|
\leq C\frac\rho\varepsilon+
\frac C{S_H}\int_{|x|\geq\rho}H^p(\nabla\Phi_{\delta,0})\,dx.
\]
{For fixed $\rho$, the change of variables $x=\delta z$ gives $\int_{\{|x|\ge\rho\}}H^p(\nabla\Phi_{\delta,0})\,dx=\int_{\{|z|\ge\rho/\delta\}}H^p(\nabla\Phi_{1,0})\,dz\to0$ as $\delta\to0$. Letting first $\delta\to0$ and then $\rho\to0$, we obtain the claim.}
}
\end{dem}

{Consider the set}
$$ \Upsilon = \left\{ u \in M \, ; \, \alpha(u) = \left(0, \dfrac{1}{2}\right) \right\} $$

\begin{lemma}
    The real number
    $ c_0 \coloneq \inf_{u \in \Upsilon} f(u) $
    satisfies
    $$ c_0 > {S_H} $$
    \label{lema12}
\end{lemma}

\begin{dem}
    {By Lemma \ref{lema11}, $\beta(\Phi_{\delta,0})=0$ for every $\delta>0$. To prove $\Upsilon\neq\varnothing$, it remains to find ${\delta}>0$ such that}
    $ \gamma(\Phi_{{\delta}, 0}) = \frac{1}{2}. $
    {By the definition of $\sigma$ and critical scaling,
    \[
    \gamma(\Phi_{\delta,0})
    =\frac1{S_H}\int_{\{H_0(z)\ge1/\delta\}}
    H^p(\nabla\Phi_{1,0}(z))\,dz.
    \]
    Since this density is integrable and has total mass $S_H$, dominated convergence gives $\gamma(\Phi_{\delta,0})\to0$ as $\delta\to0$ and $\gamma(\Phi_{\delta,0})\to1$ as $\delta\to\infty$. The map $\delta\mapsto\Phi_{\delta,0}$ is continuous in $D^{1,p}$, and $\gamma$ is continuous. The intermediate value theorem therefore provides ${\delta}>0$ with
    \[
    \gamma(\Phi_{{\delta},0})=\frac12.
    \]
    }    Thus, $(\beta(\Phi_{{\delta}, 0}), \, \gamma(\Phi_{{\delta}, 0})) = \left( 0, \frac{1}{2} \right)$. {Hence $\Upsilon\neq\emptyset$.}

    {Clearly $c_0\ge S_H$, since} 
    $$ f(u) = \int_{\mathbb{R}^N} H^p(\nabla u) \, dx + \int_{\mathbb{R}^N} a(x) |u|^p \, dx \ge \int_{\mathbb{R}^N} H^p(\nabla u) \, dx \ge {S_H} $$
    {Suppose that $c_0=S_H$, and let $(u_n)\subset\Upsilon$ satisfy $f(u_n)\to S_H$}{; in particular,}
    \begin{equation}
        |u_n|_{p^*} = 1 ~~ \mbox{ and } ~~ \alpha(u_n) = (\beta(u_n), \gamma(u_n)) = \left( 0, \frac{1}{2} \right).
        \label{eq55}
    \end{equation}
    {    By nonnegativity of $a$ and the definition of $S_H$,
    \[
    \int_{\mathbb R^N}H^p(\nabla u_n)\,dx\longrightarrow S_H,
    \qquad \int_{\mathbb R^N}a(x)|u_n|^p\,dx\longrightarrow0.
    \]
    Thus $(u_n)$ is a minimizing sequence for the sharp Sobolev quotient on $M$.
    {By compactness of minimizing sequences up to translations and dilations, there exist} a normalized extremal $u_0\in M$, parameters $\delta_n>0$, $y_n\in\mathbb R^N$ and $w_n\to0$ in $D^{1,p}$ such that
    \[
    u_n(x)=w_n(x)+\delta_n^{-(N-p)/p}
    u_0\left(\frac{x-y_n}{\delta_n}\right),
    \qquad \int_{\mathbb R^N}H^p(\nabla u_0)\,dx=S_H.
    \]
    {To prove this, we use Ekeland's variational principle {\cite{Ekeland}} and Lemma~\ref{lema3}.}
    Endowed with the distance induced by the usual $D^{1,p}$ norm, $M$ is complete, because it is closed in $D^{1,p}$. The gradient energy is $C^1$, bounded below by $S_H$ on $M$, and $(u_n)$ is a minimizing sequence for it. Ekeland's principle therefore yields $(v_n)\subset M$ such that
    \[
    \|v_n-u_n\|_{D^{1,p}}\to0,\qquad
    \int_{\mathbb R^N}H^p(\nabla v_n)\,dx\to S_H,
    \qquad
    \left\|\left(\int_{\mathbb R^N}H^p(\nabla\,\cdot)\,dx\right)'\!\big|_M(v_n)\right\|\to0.
    \]
    The sequence $(v_n)$ need not lie in $\Upsilon$.
    {Nevertheless, the weights in $\alpha$ are bounded: $0\le\sigma\le1$, and $|\nabla\hat H_0|\le C$ because $\nabla\hat H_0$ is homogeneous of degree zero and continuous on the unit sphere. Moreover, since $|\nabla(H^p)(\zeta)|\le C|\zeta|^{p-1}$ (see the proof of Lemma~\ref{lema6}), the mean value theorem along the segment from $\eta$ to $\xi$ gives
    \[
    |H^p(\xi)-H^p(\eta)|\le C\bigl(|\eta|^{p-1}|\xi-\eta|+|\xi-\eta|^p\bigr)\qquad(\xi,\eta\in\mathbb R^N).
    \]
    Applying this with $\xi=\nabla v_n$, $\eta=\nabla u_n$ and H\"older's inequality with exponents $p/(p-1)$ and $p$, we obtain}
    \[
    |\alpha(v_n)-\alpha(u_n)|
    \leq C\bigl(\|\nabla u_n\|_p^{p-1}\|\nabla(v_n-u_n)\|_p
       +\|\nabla(v_n-u_n)\|_p^p\bigr)\to0{,}
    \]
    {since $(u_n)$ is bounded in $D^{1,p}(\mathbb R^N)$ and $\|v_n-u_n\|_{D^{1,p}}\to0$.}
    Thus $\beta(v_n)\to0$ and $\gamma(v_n)\to1/2$.
    {The computation in the proof of Lemma~\ref{claim3.15}, with $a=0$ and $c=S_H$, then gives}
    \[
    \mathcal I_\infty(S_H^{(N-p)/p^2}v_n)\to\frac1N S_H^{N/p},
    \qquad
    \mathcal I_\infty'(S_H^{(N-p)/p^2}v_n)\to0
    \quad\text{in }(D^{1,p})'.
    \]
    {Up to a subsequence, $S_H^{(N-p)/p^2}v_n$ converges weakly in $D^{1,p}(\mathbb R^N)$. If its weak limit is zero, Lemma~\ref{lema3} provides translations and positive dilations of $S_H^{(N-p)/p^2}v_n$ with a nontrivial weak limit; these maps preserve {the $L^{p^*}$ norm}, the gradient energy and the Palais--Smale property. In either case, after multiplication by $S_H^{-(N-p)/p^2}$, we denote the weak limit by $u_0\neq0$. By Lemma~\ref{lema6}, the Br\'ezis--Lieb lemma {\cite{BrezisLieb}} and \eqref{desig.sob}, we obtain}
    \[
    1\geq
    \left(\int_{\mathbb R^N}|u_0|^{p^*}\,dx\right)^{p/p^*}
    +\left(1-\int_{\mathbb R^N}|u_0|^{p^*}\,dx\right)^{p/p^*}.
    \]
    {Since $u_0\neq0$ and $t^{p/p^*}+(1-t)^{p/p^*}>1$ for $t\in(0,1)$, we get $\int_{\mathbb R^N}|u_0|^{p^*}dx=1$. Hence $\int_{\mathbb R^N}H^p(\nabla u_0)\,dx\ge S_H$, and the splitting of the gradient energy shows that the gradient energy of the remainder tends to zero. Thus the rescaled sequence converges strongly to $u_0$, which gives the asserted representation of $u_n$.}

    {By the same estimate,}
    \[
    \begin{aligned}
    &\left|\alpha(u_n)-\alpha\left(\delta_n^{-(N-p)/p}
    u_0\left(\frac{\cdot-y_n}{\delta_n}\right)\right)\right|\\
    &\quad\leq C\left(\|\nabla u_0\|_p^{p-1}\|\nabla w_n\|_p
    +\|\nabla w_n\|_p^p\right)\longrightarrow0.
    \end{aligned}
    \]
    Consequently, by (\ref{eq55}),
    \begin{equation}
    \beta\left(\delta_n^{-(N-p)/p}u_0\left(\frac{\cdot-y_n}{\delta_n}\right)\right)\longrightarrow0,
    \qquad
    \gamma\left(\delta_n^{-(N-p)/p}u_0\left(\frac{\cdot-y_n}{\delta_n}\right)\right)\longrightarrow\frac12.
    \label{eq56}
    \end{equation}

    {Suppose first that $\delta_n\to\infty$ along a subsequence. The change of variables $x=y_n+\delta_nz$ gives
    \[
    1-\gamma\left(\delta_n^{-(N-p)/p}u_0\left(\frac{\cdot-y_n}{\delta_n}\right)\right)=\frac1{S_H}\int_{(B_1^{H_0}(0)-y_n)/\delta_n}H^p(\nabla u_0)\,dz\longrightarrow0,
    \]
    by the absolute continuity of the integral, since the integration sets have measure $\delta_n^{-N}|B_1^{H_0}(0)|\to0$. This contradicts (\ref{eq56}).}

   Next suppose $\delta_n\to0$. Arguing exactly as in the proof of
   Lemma~\ref{lema11}, {with $u_0$ in place of $\Phi_{1,0}$, we obtain} that,
   if $|y_n|\geq\varepsilon>0$ along a subsequence, then
   \[
   \beta\left(\delta_n^{-(N-p)/p}u_0\left(\frac{\cdot-y_n}{\delta_n}\right)\right)
   -\nabla\hat H_0(y_n)\longrightarrow0.
   \]
    This contradicts the first limit in (\ref{eq56}), because Euler's identity gives
    \[
    |\nabla\hat H_0(y_n)|\geq\frac{\hat H_0(y_n)}{|y_n|}
    \geq\min_{|x|=1}\hat H_0(x)>0.
    \]
    {Thus $y_n\to0$. For large $n$ we have $H_0(y_n)<1/2$, so $H_0(x)\ge1$ implies $H_0(x-y_n)>1/2$, and the change of variables $x=y_n+\delta_nz$ gives
    \[
    \gamma\left(\delta_n^{-(N-p)/p}u_0\left(\frac{\cdot-y_n}{\delta_n}\right)\right)\le\frac1{S_H}\int_{\{H_0(z)\ge1/(2\delta_n)\}}H^p(\nabla u_0)\,dz\longrightarrow0,
    \]
    again contradicting (\ref{eq56}).}

    We may therefore assume $\delta_n\to\tilde\delta\in(0,\infty)$. If $|y_n|\to\infty$, split the integral defining $\beta$ into $|x-y_n|\leq\rho|y_n|$ and its complement, with $0<\rho<1/2$. {On the first region the weight $\nabla\hat H_0$ differs from $\nabla\hat H_0(y_n)$ by at most $C\rho$, by the estimate for $\nabla\hat H_0$ in the proof of Lemma~\ref{lema11}; on the complement the integral of the energy density tends to zero, since $\delta_n$ remains bounded. Letting first} $n\to\infty$ and then $\rho\to0$ again yields the preceding convergence to $\nabla\hat H_0(y_n)$, contradicting (\ref{eq56}).

    Thus, after a subsequence, $y_n\to\bar y$ and $\delta_n\to\tilde\delta\in(0,\infty)$. Continuity of translations and dilations in $D^{1,p}$ gives
    \[
    u_n\longrightarrow\tilde\delta^{-(N-p)/p}
    u_0\left(\frac{\cdot-\bar y}{\tilde\delta}\right)
    \quad\text{strongly in }D^{1,p}(\mathbb R^N).
    \]
    {The extremal $u_0$ does not change sign. Indeed, otherwise \eqref{desig.sob}, applied to $u_0^+$ and to $-u_0^-$, would give
    \[
    S_H=\int_{\mathbb R^N}H^p(\nabla u_0)\,dx\ge S_H\left[\left(\int_{\mathbb R^N}(u_0^+)^{p^*}dx\right)^{p/p^*}+\left(\int_{\mathbb R^N}(u_0^-)^{p^*}dx\right)^{p/p^*}\right]>S_H,
    \]
    because the two integrals are positive, add up to $1$, and $p/p^*<1$.} {Its Euler--Lagrange equation reads $-\Delta_p^Hu_0=\lambda|u_0|^{p^*-2}u_0$ for some $\lambda>0$. If $u_0\geq0$, it is a nonnegative nontrivial weak supersolution of $-\operatorname{div}A(\nabla u_0)=0$, and the weak Harnack inequality of Trudinger \cite{Trudinger}, applied as in the proof of Lemma~\ref{lema:energy}(ii), gives $u_0>0$ almost everywhere; if $u_0\leq0$, the same argument applies to $-u_0$ and the operator associated with $\widehat H(\xi)=H(-\xi)$. Hence $|u_0|>0$ almost everywhere.}
    {Since $\int_{\mathbb R^N}a(x)|u_n|^p\,dx\to0$, Fatou's lemma gives}
    \[
    \begin{aligned}
    0&\geq\int_{\mathbb R^N}a(x)
    \left|\tilde\delta^{-(N-p)/p}u_0\left(\frac{x-\bar y}{\tilde\delta}\right)\right|^p\,dx>0,
    \end{aligned}
    \]
    where strict positivity follows from $a\geq0$ and $|\{a>0\}|>0$.
    This contradiction proves $c_0>S_H$.
    }
\end{dem}

\begin{lemma}
    There exists $\delta_1 : 0 < \delta_1 < \frac{1}{2}$ such that
    \begin{enumerate}
        \item[a)] $f(\Phi_{\delta_1, y}) < \frac{{S_H} + c_0}{2}, \quad \forall y \in \mathbb{R}^N$
        \item[b)] $\gamma(\Phi_{\delta_1, y}) < \frac{1}{2}, \quad \forall y\in\R^N \, ; \, H_0(y) < \frac{1}{2}$
        \item[c)] {$\langle\beta(\Phi_{\delta_1,y}),y\rangle>\frac12\hat H_0(y)$ for every $y$ with $H_0(y)\geq\frac12$.}
    \end{enumerate}
    \label{lema13}
\end{lemma}

\begin{dem}
{Item a) follows from Lemma \ref{lema9}, choosing $\delta_1$ sufficiently small. For b), if $H_0(y)<1/2$ and $H_0(x)\geq1$, subadditivity gives $H_0(x-y)>1/2$. Hence
\[
\gamma(\Phi_{\delta,y})
\leq\frac1{S_H}\int_{\{H_0(x-y)\geq1/2\}}H^p(\nabla\Phi_{\delta,y}(x))\,dx
=\frac1{S_H}\int_{\{H_0(x)\geq1/2\}}H^p(\nabla\Phi_{\delta,0}(x))\,dx\longrightarrow0,
\]
{uniformly in $y$ with $H_0(y)<1/2$, since $\int_{\{H_0(x)\ge1/2\}}H^p(\nabla\Phi_{\delta,0})\,dx=\int_{\{H_0(z)\ge1/(2\delta)\}}H^p(\nabla\Phi_{1,0})\,dz\to0$ as $\delta\to0$.}
For c), Euler's identity for the positively homogeneous polar, already stated in Section 2, gives
\[
\langle\nabla\hat H_0(y),y\rangle=\hat H_0(y)>0\quad(y\neq0).
\]
By equivalence with the Euclidean norm, $H_0(y)\geq1/2$ keeps $y$ uniformly away from zero, and $\hat H_0(y)/|y|$ has a positive lower bound. Lemma \ref{lema11} therefore allows us to choose $\delta_1$ so small that
\[
|\beta(\Phi_{\delta_1,y})-\nabla\hat H_0(y)|
<\frac12\min_{|x|=1}\hat H_0(x).
\]
Taking the scalar product with $y$ proves c). {Diminishing $\delta_1$ if necessary, we may also assume that $\delta_1<1/2$.}}
\end{dem}
 
\begin{lemma}
    There exists $\delta_2 > \frac{1}{2}$ such that
    \begin{enumerate}
        \item[a)] $f(\Phi_{\delta_2, y}) < \frac{{S_H} + c_0}{2}, \quad \forall y \in \mathbb{R}^N$
        \item[b)] $\gamma(\Phi_{\delta_2, y}) > \frac{1}{2}, \quad \forall y \in \mathbb{R}^N$
    \end{enumerate}
    \label{lema14}
\end{lemma}

\begin{dem}
    {By Lemma~\ref{lema9}, for every $\varepsilon > 0$ there exist $\underline{\delta}, \bar{\delta} > 0$ such that}
    $$ \sup_{y \in \mathbb{R}^N} f(\Phi_{\delta, y}) < {S_H} + \varepsilon, \quad \forall \delta \in (0, \underline{\delta}] \cup [\bar{\delta}, \infty). $$
    {    Choosing $\varepsilon=(c_0-S_H)/2$, Lemma~\ref{lema9} gives a) for every sufficiently large $\delta_2$.
    For b), the change of variables $x=y+\delta z$ gives
    \[
    1-\gamma(\Phi_{\delta,y})
    =\frac1{S_H}\int_{\delta^{-1}(B_1^{H_0}(0)-y)}
    H^p(\nabla\Phi_{1,0}(z))\,dz.
    \]
    These sets have measure $\delta^{-N}|B_1^{H_0}(0)|$, independently of $y$. Absolute continuity of the integral of $H^p(\nabla\Phi_{1,0})\in L^1$ therefore implies
    \[
    \sup_{y\in\mathbb R^N}|1-\gamma(\Phi_{\delta,y})|\longrightarrow0
    \quad\text{as }\delta\to\infty.
    \]
    {Hence a) and b) hold for every sufficiently large $\delta_2$, and we may take $\delta_2>1/2$.}
    }\end{dem}

\begin{lemma}
    There exists $R > 0$ such that
    \begin{enumerate}
        \item[a)] $f(\Phi_{\delta, y}) < \frac{{S_H} + c_0}{2}, \quad \forall y \in\R^N; \, H_0(y) \ge R \quad \text{and} \quad \delta \in [\delta_1, \delta_2]$
        \item[b)] $\langle \beta(\Phi_{\delta, y}), \, y \rangle_{\mathbb{R}^N} > 0, \quad \forall y ; \, H_0(y) \ge R \quad \text{and} \quad \delta \in [\delta_1, \delta_2]$
    \end{enumerate}
    \label{lema15}
\end{lemma}

\begin{dem}
    {    {Part a) follows from Lemma~\ref{lema9}\,b), since $f(\Phi_{\delta,y})=S_H+\int_{\mathbb R^N}a(x)|\Phi_{\delta,y}|^p\,dx$ and $c_0>S_H$.}
    }    {For b), critical scaling gives
    \[
    \beta(\Phi_{\delta,y})=\beta(\Phi_{\delta/|y|,\,y/|y|})\qquad(y\neq0),
    \]
    because $\nabla\hat H_0$ is homogeneous of degree zero.
    For $\delta\in[\delta_1,\delta_2]$, Lemma \ref{lema11} applied to the centers $y/|y|$ yields
    \[
    \sup_{\delta\in[\delta_1,\delta_2]}
    |\beta(\Phi_{\delta,y})-\nabla\hat H_0(y)|\longrightarrow0
    \quad\text{as }|y|\to\infty.
    \]
    Since $\hat H_0(y)\geq |y|\min_{|x|=1}\hat H_0(x)>0$, Euler's identity implies, for all sufficiently large $H_0(y)$,
    \[
    \langle\beta(\Phi_{\delta,y}),y\rangle
    \geq\hat H_0(y)-|y|\,|\beta(\Phi_{\delta,y})-\nabla\hat H_0(y)|>0,
    \]
    uniformly for $\delta\in[\delta_1,\delta_2]$. {Taking $R$ larger if necessary, both a) and b) hold.}}    \end{dem}

    {Consider the set}
    $$ V = \left\{ (y, \delta) \in \mathbb{R}^N \times (0, \infty) \,;\, H_0(y) < R \quad \text{and} \quad \delta \in (\delta_1, \delta_2) \right\} = B_R^{H_0}(0) \times (\delta_1, \delta_2) $$
    and the function $Q : \mathbb{R}^N \times (0, \infty) \to D^{1,p}(\mathbb{R}^N)$ given by
    $$ Q(y, \delta) = \Phi_{\delta, y} \, . $$
    {The map $Q$ is continuous and $Q(\overline V)\subset\Sigma\cap M$. Let}
    $$ \Theta = \{ Q(y, \delta) \,;\, (y, \delta) \in \overline{V} \} $$
    $$ \mathcal{H} = \left\{ h \in C\left( \Sigma \cap M \,;\, \Sigma \cap M \right) \,;\, h(u) = u \quad \forall u : f(u) < \frac{{S_H} + c_0}{2} \right\} $$
    $$ \Gamma = \left\{ A \subset \Sigma \cap M \,;\, A = h(\Theta), \quad h \in \mathcal{H} \right\} $$

\begin{lemma}
    Let $F : \overline{V} \to \mathbb{R}^{N+1}$ be given by
    $$ F(y, \delta) = (\alpha \circ Q)(y, \delta) = \frac{1}{{S_H}} \int_{\mathbb{R}^N} \left( {\nabla\hat H_0(x)}, \, \sigma(x) \right) H^p(\nabla \Phi_{\delta, y}) \, dx $$
    {Then the Brouwer degree}
    $$ d\left(F, \, V, \, \left(0, \frac{1}{2}\right)\right) = 1.$$
    \label{lema16}
\end{lemma}

\begin{dem}
{We have $\delta_1<1/2<\delta_2$, so $(0,1/2)\in V$.
Consider the homotopy
\[
\mathcal Z(t,y,\delta)=
\bigl(t\beta(\Phi_{\delta,y})+(1-t)y,\,
 t\gamma(\Phi_{\delta,y})+(1-t)\delta\bigr),\qquad0\leq t\leq1.
\]
The boundary consists of the lateral surface $H_0(y)=R$ and the two faces $\delta=\delta_1,\delta_2$.
On the lateral surface, Lemma \ref{lema15}(b) gives
\[
\langle t\beta(\Phi_{\delta,y})+(1-t)y,y\rangle
=t\langle\beta(\Phi_{\delta,y}),y\rangle+(1-t)|y|^2>0.
\]
On the lower face, if $H_0(y)<1/2$, Lemma \ref{lema13}(b) and $\delta_1<1/2$ show that the last component is strictly below $1/2$.
If $H_0(y)\geq1/2$, Lemma \ref{lema13}(c) gives instead
\[
\langle t\beta(\Phi_{\delta_1,y})+(1-t)y,y\rangle
>0.
\]
On the upper face, Lemma \ref{lema14}(b) and $\delta_2>1/2$ show that the last component is strictly above $1/2$.
Consequently $(0,1/2)\notin\mathcal Z(t,\partial V)$ for all $t\in[0,1]$.
At $t=0$ the homotopy is the identity, and at $t=1$ it is $F$.
Homotopy invariance therefore yields
\[
d(F,V,(0,1/2))=d(I_V,V,(0,1/2))=1.
\]
}
\end{dem}

\begin{lemma}
    If $A \in \Gamma$, then {$A\cap\Upsilon\neq\emptyset$}.
    \label{lema17}
\end{lemma}

\begin{dem}
{Let $A=h(\Theta)$ with $h\in\mathcal H$. By Lemmas~\ref{lema13}--a), \ref{lema14}--a), and \ref{lema15}--a),
\[
f(Q(y,\delta))<\frac{S_H+c_0}{2}
\quad\text{for every }(y,\delta)\in\partial V.
\]
Hence $h(Q(y,\delta))=Q(y,\delta)$ on $\partial V$, and consequently
$\alpha\circ h\circ Q=F$ there. The straight-line homotopy
\[
(t,y,\delta)\longmapsto
 t(\alpha\circ h\circ Q)(y,\delta)+(1-t)F(y,\delta)
\]
is therefore equal to $F$ on the boundary for every $t\in[0,1]$. By Lemma~\ref{lema16}, $(0,1/2)\notin F(\partial V)$, so this homotopy is admissible for the Brouwer degree. Thus
\[
d(\alpha\circ h\circ Q,V,(0,1/2))
=d(F,V,(0,1/2))=1.
\]
There exists $(\bar y,\bar\delta)\in V$ such that
\begin{equation}
(\alpha\circ h\circ Q)(\bar y,\bar\delta)=(0,1/2).
\label{eq57}
\end{equation}
Since $h(Q(\bar y,\bar\delta))\in A\subset\Sigma\cap M$, this point belongs to $A\cap\Upsilon$, proving the claim.
}
\end{dem}

{Let}
\begin{itemize}
    \item $c \coloneq \inf_{A \in \Gamma} \sup_{u \in A} f(u)$  
    \item $K_c \coloneq \left\{ u \in \Sigma \cap M \,;\, f(u) = c \quad \text{and} \quad f'|_M(u) = 0 \right\}$
    \item for each $s \in \mathbb{R}$, $f^s \coloneq \{ u \in \Sigma \cap M \,;\, f(u) \le s \}$
\end{itemize}

{\begin{remark}\label{rem:sign}
In the Euclidean case one may replace $u$ by $|u|$, since $\int_{\mathbb R^N}|\nabla|u||^p\,dx=\int_{\mathbb R^N}|\nabla u|^p\,dx$, and then apply the standard deformation lemma on $M$. If $H$ is not even, this fails in general, because
\[
\int_{\mathbb R^N}H^p(\nabla|u|)\,dx=\int_{\{u>0\}}H^p(\nabla u)\,dx+\int_{\{u<0\}}\widehat H^p(\nabla u)\,dx,
\qquad \widehat H(\xi)=H(-\xi),
\]
which differs from $\int_{\mathbb R^N}H^p(\nabla u)\,dx$ in general. Moreover, the flow of a pseudo-gradient field on $M$ need not preserve $\Sigma$. {It is therefore convenient to work in $\Sigma\cap M$ and to use the explicit deformation of Lemma~\ref{lem:positive-deformation}, which preserves $\Sigma$ by construction.}
{Nonnegativity can also be obtained by truncation: if $u$ is a critical point of the functional with $|u|^{p^*}$ replaced by $(u^+)^{p^*}$, testing with $-u^-$ gives $\int_{\mathbb R^N}\bigl(\widehat H^p(\nabla u^-)+a(x)(u^-)^p\bigr)dx=0$, hence $u\ge0$, and evenness of $H$ is not needed; along Palais--Smale sequences the same test gives $u_n^-\to0$, so Theorem~\ref{teo1} applies to $(u_n^+)$. We keep the original functional and work in $\Sigma\cap M$; the deformation of Lemma~\ref{lem:positive-deformation} stays in $\Sigma$, needs no pseudo-gradient flow and does not increase $f$.}
 {The auxiliary map $u\mapsto v$ used there is of the type introduced by Bartsch and Liu \cite{BartschLiu} and by Bartsch, Liu and Weth \cite{BartschLiuWeth} for $p$-Laplacian equations; here it is combined with the constraint $\|u\|_{p^*}=1$ and with a deformation along segments instead of a flow.}
\end{remark}}

\begin{lemma}[A deformation preserving nonnegativity]
\label{lem:positive-deformation}
{Let $c\in(S_H,2^{p/N}S_H)$ and suppose $K_c=\varnothing$. There exist $\varepsilon_0>0$ and a continuous map
\[
\eta:[0,1]\times(M\cap\Sigma)\longrightarrow M\cap\Sigma
\]
such that $\eta(0,u)=u$, $f(\eta(t,u))\leq f(u)$, and
\[
\eta(t,u)=u\quad\text{if }|f(u)-c|\geq\varepsilon_0,
\qquad
\eta(1,f^{c+\varepsilon_0/2})\subset f^{c-\varepsilon_0/2}.
\]
The number $\varepsilon_0$ may be chosen arbitrarily small.}
\end{lemma}
\begin{dem}
{For $u\in M\cap\Sigma$, let $v\in D^{1,p}(\mathbb R^N)$ be the unique weak solution of
\[
-\operatorname{div}\bigl(H^{p-1}(\nabla v)\nabla H(\nabla v)\bigr)
+a(x)|v|^{p-2}v=f(u)u^{p^*-1}.
\]
{The functional}
\[
J(v)=\frac1p f(v)-f(u)\int_{\mathbb R^N}u^{p^*-1}v\,dx
\]
{is well defined on $D^{1,p}(\mathbb R^N)$ by $a\in L^{N/p}(\mathbb R^N)$, the Sobolev inequality and H\"older's inequality; here $u^{p^*-1}$ makes sense because $u\ge0$, as $u\in\Sigma$. It is coercive, and it is strictly convex because $H^p$ is strictly convex (Section 2), $a\ge0$ and $s\mapsto|s|^p$ is convex.}
{Moreover, $J$ is of class $C^1$ and convex, hence weakly lower semicontinuous on the reflexive space $D^{1,p}(\mathbb R^N)$. Therefore $J$ has a minimizer, which is unique by strict convexity and satisfies $J'(v)=0$, that is, it is a weak solution of the equation above. Conversely, every weak solution is a critical point of the convex $C^1$ functional $J$, hence a global minimizer, and so it coincides with $v$.}
{Since $u\ge0$ and $f(u)>0$, testing the equation with $-v^-$, for which $\nabla(-v^-)=\mathbf 1_{\{v<0\}}\nabla v$, gives}
\[
\int_{\{v<0\}}H^p(\nabla v)\,dx+\int a(x)(v^-)^p\,dx
=-f(u)\int u^{p^*-1}v^-\,dx\leq0,
\]
{Both terms on the left-hand side are nonnegative, because $a\ge0$; hence $\nabla v^-=0$ almost everywhere, and $v^-=0$ since $v^-\in D^{1,p}(\mathbb R^N)$. Thus $v\geq0$.}
{The map $u\mapsto v$ is continuous from $M\cap\Sigma$ into $D^{1,p}(\mathbb R^N)$. Indeed, let $u_n\to u$ in $D^{1,p}(\mathbb R^N)$, and let $v_n$ and $v$ be the corresponding solutions. Since $v_n,v\ge0$, the weak formulations of the equations for $v_n$ and $v$, tested with $v_n-v\in D^{1,p}(\mathbb R^N)$ and subtracted, give
\[
\begin{aligned}
&\int_{\mathbb R^N}\bigl(H^{p-1}(\nabla v_n)\nabla H(\nabla v_n)-H^{p-1}(\nabla v)\nabla H(\nabla v)\bigr)\cdot\nabla(v_n-v)\,dx
+\int_{\mathbb R^N}a(x)\bigl(v_n^{p-1}-v^{p-1}\bigr)(v_n-v)\,dx\\
&\qquad=\int_{\mathbb R^N}\bigl(f(u_n)u_n^{p^*-1}-f(u)u^{p^*-1}\bigr)(v_n-v)\,dx.
\end{aligned}
\]
Since $H^{p-1}\nabla H=\nabla(H^p/p)$, the uniform monotonicity estimate of Section 2 bounds the first integral from below by $c\int_{\mathbb R^N}|\nabla(v_n-v)|^p\,dx=c\|v_n-v\|_{D^{1,p}}^p${when $p\ge2$}. The second integral is nonnegative, because $a\ge0$ and $s\mapsto s^{p-1}$ is nondecreasing on $[0,\infty)$. The right-hand side is at most
$\bigl\|f(u_n)u_n^{p^*-1}-f(u)u^{p^*-1}\bigr\|_{(D^{1,p}(\mathbb R^N))'}\|v_n-v\|_{D^{1,p}}$. Therefore
\[
c\|v_n-v\|_{D^{1,p}}^p\le\bigl\|f(u_n)u_n^{p^*-1}-f(u)u^{p^*-1}\bigr\|_{(D^{1,p}(\mathbb R^N))'}\|v_n-v\|_{D^{1,p}},
\]
and dividing by $\|v_n-v\|_{D^{1,p}}$ when it is nonzero,
\[
\|v_n-v\|_{D^{1,p}}^{p-1}\le c^{-1}\bigl\|f(u_n)u_n^{p^*-1}-f(u)u^{p^*-1}\bigr\|_{(D^{1,p}(\mathbb R^N))'}.
\]
{If $1<p<2$, testing the equation for $v_n$ with $v_n$ gives $f(v_n)=f(u_n)\int u_n^{p^*-1}v_n\,dx\le f(u_n)\|v_n\|_{p^*}\le Cf(u_n)f(v_n)^{1/p}$ by \eqref{desig.sob} and \eqref{desig}, so $(v_n)$ is bounded in $D^{1,p}(\mathbb R^N)$. }
{By \eqref{eq:monot-p-small} and H\"older's inequality with exponents $2/p$ and $2/(2-p)$,
\[
\begin{aligned}
&\int_{\mathbb R^N}\bigl(H^{p-1}(\nabla v_n)\nabla H(\nabla v_n)-H^{p-1}(\nabla v)\nabla H(\nabla v)\bigr)\cdot\nabla(v_n-v)\,dx\\
&\qquad\ge c\|v_n-v\|_{D^{1,p}}^2\bigl\||\nabla v_n|+|\nabla v|\bigr\|_p^{p-2}\ge c'\|v_n-v\|_{D^{1,p}}^2,
\end{aligned}
\]
where the last factor is bounded from below because $p-2<0$ and $(v_n)$ is bounded.} {Hence the argument above gives $\|v_n-v\|_{D^{1,p}}\le C\bigl\|f(u_n)u_n^{p^*-1}-f(u)u^{p^*-1}\bigr\|_{(D^{1,p}(\mathbb R^N))'}$.} In both cases, the right-hand side tends to zero, because $f$ is continuous on $D^{1,p}(\mathbb R^N)$, $u_n^{p^*-1}\to u^{p^*-1}$ in $L^{p^*/(p^*-1)}(\mathbb R^N)$ by the Sobolev embedding, and $L^{p^*/(p^*-1)}(\mathbb R^N)\subset(D^{1,p}(\mathbb R^N))'$ continuously.}

Testing with $u$ and $v$, respectively, and using the convex support inequality $\nabla H(\xi)\cdot\zeta\leq H(\zeta)$, yields
\[
f(u)\leq f(v)^{(p-1)/p}f(u)^{1/p},
\qquad f(v)=f(u)\int u^{p^*-1}v\,dx.
\]
Thus $f(v)\geq f(u)>0$. For $0\leq t\leq1$, H\"older gives
\[
\|(1-t)u+tv\|_{p^*}\geq(1-t)+t\frac{f(v)}{f(u)}\geq1.
\]
Convexity and positive homogeneity of $f^{1/p}$ give
\[
f((1-t)u+tv)^{1/p}\leq(1-t)f(u)^{1/p}+tf(v)^{1/p}.
\]
{The next estimate shows that $f$ does not increase along the deformation constructed below}{: by the last two inequalities,}
\[
\begin{aligned}
f\left(\frac{(1-t)u+tv}{\|(1-t)u+tv\|_{p^*}}\right)^{1/p}
&\leq f(u)^{1/p}
\frac{(1-t)+t(f(v)/f(u))^{1/p}}{(1-t)+t f(v)/f(u)}\\
&\leq f(u)^{1/p}.
\end{aligned}
\]
{Moreover, by H\"older's inequality and the identity $f(v)=f(u)\int u^{p^*-1}v\,dx$, we have $\|v\|_{p^*}\ge\int u^{p^*-1}v\,dx=f(v)/f(u)$. Since $f$ is positively homogeneous of degree $p$ and $f(v)\ge f(u)$, it follows that}
\[
f\left(\frac v{\|v\|_{p^*}}\right)=\frac{f(v)}{\|v\|_{p^*}^p}\leq f(v)\left(\frac{f(u)}{f(v)}\right)^p=\frac{f(u)^p}{f(v)^{p-1}}\leq f(u).
\]
{Integrating the uniform monotonicity estimate of Section 2 along the segment from $\nabla v$ to $\nabla u$, and using the convexity of $s\mapsto|s|^p$ and $a\ge0$, we obtain the uniform convexity estimate
\[
f(u)\ge f(v)+f'(v)(u-v)+C\|u-v\|_{D^{1,p}}^p{,\qquad p\ge2}.
\]
This estimate}, together with the equation for $v$, gives
\[
C\|u-v\|_{D^{1,p}}^p\leq(p-1)(f(v)-f(u)){,\qquad p\ge2}.
\]
{If $1<p<2$, the same integration, now with \eqref{eq:monot-p-small}, $|\nabla v+t\nabla(u-v)|+|\nabla v|\le2(|\nabla u|+|\nabla v|)$ and H\"older's inequality as above, gives
\[
C\|u-v\|_{D^{1,p}}^2\bigl(\|u\|_{D^{1,p}}+\|v\|_{D^{1,p}}\bigr)^{p-2}\le(p-1)(f(v)-f(u)).
\]}
Indeed, the linear term in that estimate is
$p\langle f'(v)/p,u-v\rangle=p(f(u)-f(v))$.
{In particular, $f(v)=f(u)$ forces $u=v$, and this fixed-point condition is equivalent to $f'|_M(u)=0$.}

{We claim that the quantity $f(u)-f(v/\|v\|_{p^*})$ is bounded away} from zero for $u\in M\cap\Sigma$ whose energies are sufficiently close to $c$. Otherwise there would be a sequence $u_n$ with $f(u_n)\to c$ and
\[
f(u_n)-f\left(\frac{v_n}{\|v_n\|_{p^*}}\right)\to0.
\]
Testing the auxiliary equation with $v_n$ and using Sobolev shows that $f(v_n)$ is bounded. {The inequality $f(v/\|v\|_{p^*})\le f(u)^p/f(v)^{p-1}$ now implies} $f(v_n)-f(u_n)\to0$, and hence{, since $(u_n)$ and $(v_n)$ are bounded,} $v_n-u_n\to0$ in $D^{1,p}$.
{If $p\ge2$, the Hessian bound of Section 2 and the mean value theorem give $|H^{p-1}(\xi)\nabla H(\xi)-H^{p-1}(\eta)\nabla H(\eta)|\le C(|\xi|+|\eta|)^{p-2}|\xi-\eta|$ and $|s^{p-1}-r^{p-1}|\le(p-1)(s+r)^{p-2}|s-r|$ for $s,r\ge0$.} {If $1<p<2$, \eqref{eq:A-increment} gives instead the bounds $C|\xi-\eta|^{p-1}$ and $C|s-r|^{p-1}$.} {Together with H\"older's inequality, $a\in L^{N/p}(\mathbb R^N)$ and \eqref{desig.sob}, these estimates show that the gradient operator $w\mapsto-\operatorname{div}\bigl(H^{p-1}(\nabla w)\nabla H(\nabla w)\bigr)$ and the potential operator $w\mapsto a(x)|w|^{p-2}w$ are uniformly continuous from bounded subsets of $D^{1,p}(\mathbb R^N)$ into $(D^{1,p}(\mathbb R^N))'$. Since $(u_n)$ and $(v_n)$ are bounded and $v_n-u_n\to0$, replacing $v_n$ by $u_n$ in the equation for $v_n$ gives}, uniformly for test functions of bounded $D^{1,p}$ norm,
\[
\begin{aligned}
&\int H^{p-1}(\nabla u_n)\langle\nabla H(\nabla u_n),\nabla\varphi\rangle\,dx
+\int a(x)u_n^{p-1}\varphi\,dx\\
&\hspace{25mm}-f(u_n)\int u_n^{p^*-1}\varphi\,dx\longrightarrow0.
\end{aligned}
\]
{Thus $f'|_M(u_n)\to0$, and Lemma~\ref{claim3.15} gives a strongly convergent subsequence with limit in $M\cap\Sigma$ at level $c$, contradicting $K_c=\varnothing$.}

Choose $\varepsilon_0>0$ so small that whenever $|f(u)-c|\leq\varepsilon_0$, {the quantity $f(u)-f(v/\|v\|_{p^*})$ is greater than $2\varepsilon_0$. Define}
\[
\eta(t,u)=
\frac{u+t\min\{1,\,2(\varepsilon_0-|f(u)-c|)^+/\varepsilon_0\}(v-u)}
{\left\|u+t\min\{1,\,2(\varepsilon_0-|f(u)-c|)^+/\varepsilon_0\}(v-u)\right\|_{p^*}}.
\]
{By the segment estimate, the denominator is at least $1$. The map $\eta$ is continuous, takes values in $M\cap\Sigma$, does not increase $f$, and fixes every $u$ with $|f(u)-c|\geq\varepsilon_0$.}
If $f(u)\leq c-\varepsilon_0/2$, {then $f(\eta(1,u))\le f(u)\le c-\varepsilon_0/2$.} Otherwise, for $f(u)\leq c+\varepsilon_0/2$, {the cutoff equals $1$ at $t=1$ and $f(u)-f(v/\|v\|_{p^*})>2\varepsilon_0$.} Hence $f(\eta(1,u))<c-\varepsilon_0/2$. This proves the lemma.
}
\end{dem}

\begin{dem}{\bf (of Theorem \ref{teo2})}
{Since the identity belongs to $\mathcal H$, $\Theta\in\Gamma$. Compactness of $\overline V$, continuity of $Q$ and Lemma \ref{lema10} give
\begin{equation}
c\leq\max_{u\in\Theta}f(u)<2^{p/N}S_H.
\label{eq58}
\end{equation}
For every $A\in\Gamma$, Lemma \ref{lema17} supplies $u\in A$ with $\alpha(u)=(0,1/2)$, so $u\in\Upsilon$ and $f(u)\geq c_0$. Therefore
\begin{equation}
c\geq c_0>S_H.
\label{eq59}
\end{equation}
Suppose $K_c=\varnothing$. Apply Lemma \ref{lem:positive-deformation}, decreasing $\varepsilon_0$ if necessary so that
\[
c-\varepsilon_0>\frac{S_H+c_0}{2}.
\]
The map $\eta(1,\cdot)$ belongs to $\mathcal H$, since it fixes every point with $f(u)<(S_H+c_0)/2$.
Choose $\tilde A\in\Gamma$ with
\[
\sup_{u\in\tilde A}f(u)<c+\varepsilon_0/2.
\]
Writing $\tilde A=h(\Theta)$, the composition $\eta(1,\cdot)\circ h$ still belongs to $\mathcal H$. Thus $\eta(1,\tilde A)\in\Gamma$, whereas
\[
\sup_{u\in\eta(1,\tilde A)}f(u)\leq c-\varepsilon_0/2<c,
\]
contradicting the definition of $c$.
Consequently $K_c\neq\varnothing$, which proves Theorem \ref{teo2}.
{For $\tilde u_0\in K_c$, the rescaling $u=c^{(N-p)/p^2}\tilde u_0$ is a nonnegative, nonzero weak solution of $(P)$ with $\mathcal I(u)=\frac1Nc^{N/p}\in\bigl(\frac1NS_H^{N/p},\frac2NS_H^{N/p}\bigr)$, by Lemma~\ref{claim3.15} and \eqref{eq58}--\eqref{eq59}.

It remains to show that $u>0$ almost everywhere. Since $u\ge0$ solves $(P)$, with $A(\xi)=H^{p-1}(\xi)\nabla H(\xi)$, $A(0)=0$, it satisfies $-\operatorname{div}A(\nabla u)+a(x)u^{p-1}\ge0$ weakly. For a nonnegative $\varphi\in C_0^\infty(\mathbb R^N)$ and $\epsilon>0$, the function $\varphi^p(u+\epsilon)^{1-p}$ belongs to $D^{1,p}(\mathbb R^N)$ and is an admissible test function. Using $A(\xi)\cdot\xi=H^p(\xi)$, $|A(\xi)|\le C|\xi|^{p-1}$, the homogeneity of degree $p-1$ of $A$ and $u/(u+\epsilon)\le1$, we obtain
\[
(p-1)\int_{\mathbb R^N}\varphi^pH^p(\nabla\log(u+\epsilon))\,dx\le Cp\int_{\mathbb R^N}\varphi^{p-1}|\nabla\log(u+\epsilon)|^{p-1}|\nabla\varphi|\,dx+\int_{\mathbb R^N}a(x)\varphi^p\,dx.
\]
By \eqref{desig} and Young's inequality,
\[
\int_{\mathbb R^N}\varphi^p|\nabla\log(u+\epsilon)|^p\,dx\le C\left(\int_{\mathbb R^N}|\nabla\varphi|^p\,dx+\int_{\mathbb R^N}a(x)\varphi^p\,dx\right),
\]
uniformly in $\epsilon$; the last integral is finite because $a\in L^1_{\rm loc}(\mathbb R^N)$. Let $B$ be a ball and suppose that $\{u=0\}\cap B$ has positive measure. Choosing $\varphi=1$ on $B$ and applying the Poincar\'e inequality on $B$ to $\log(1+u/\epsilon)$,
{which belongs to $D^{1,p}(\mathbb R^N)$ because $s\mapsto\log(1+s/\epsilon)$ is Lipschitz on $[0,\infty)$ and vanishes at $0$ (note that $0\le\log(1+u/\epsilon)\le u/\epsilon$), and which} vanishes on $\{u=0\}\cap B$ and has $\nabla\log(1+u/\epsilon)=\nabla\log(u+\epsilon)$, we get a bound for $\int_B\log^p(1+u/\epsilon)\,dx$ independent of $\epsilon${; here the Poincar\'e constant depends only on $B$ and on $|\{u=0\}\cap B|>0$, and not on $\epsilon$}. Since $\log(1+u/\epsilon)\to\infty$ on $\{u>0\}$ as $\epsilon\to0$, Fatou's lemma gives $|\{u>0\}\cap B|=0$. Hence, on every ball, either $u=0$ a.e. or $u>0$ a.e. Since $u\not\equiv0$, applying this to an increasing sequence of balls exhausting $\mathbb R^N$ gives $u>0$ almost everywhere. This proves Theorem~\ref{thm:main-existence}.}
}
\end{dem}

\bigskip

\noindent\textbf{Data availability statement:}
This manuscript does not use any data.

\medskip

\noindent\textbf{{Acknowledgements and conflicts of interest}:}
The authors declare that they have no known competing financial
interests or personal relationships that could have appeared to
influence the work reported in this paper.

\end{document}